\documentclass[11pt]{amsart}

\usepackage[margin=1in]{geometry}
\usepackage{amsmath,amssymb,amsthm,mathtools}
\usepackage{array,booktabs,longtable,enumitem,microtype}
\usepackage{xcolor}

\usepackage{tikz-cd}
\usepackage[colorlinks=true,linkcolor=blue!55!black,citecolor=blue!55!black,
  urlcolor=blue!55!black,
  pdftitle={A K-theory obstruction to ranks of Ulrich Bundles},
  pdfauthor={Ajneet Dhillon, Bhargavi Ramanathan, Jaden Visscher},
  pdfsubject={Ulrich bundles, algebraic K-theory, and rank divisibility}]{hyperref}

\newcommand{\PP}{\mathbb P}
\newcommand{\CC}{\mathbb C}
\newcommand{\QQ}{\mathbb Q}
\newcommand{\ZZ}{\mathbb Z}
\newcommand{\cO}{\mathcal O}
\newcommand{\ch}{\operatorname{ch}}
\newcommand{\td}{\operatorname{td}}
\newcommand{\rk}{\operatorname{rk}}

\theoremstyle{plain}
\newtheorem{theorem}{Theorem}[section]
\newtheorem{proposition}[theorem]{Proposition}
\newtheorem{lemma}[theorem]{Lemma}
\newtheorem{corollary}[theorem]{Corollary}

\newtheorem*{introtheorem}{Theorem~\ref{thm:v2-ci}}
\newtheorem*{introcorollary}{Corollary~\ref{cor:v2-hyp}}

\theoremstyle{definition}
\newtheorem{definition}[theorem]{Definition}
\newtheorem{example}[theorem]{Example}

\theoremstyle{remark}

\newtheorem*{remark*}{Remark}

\numberwithin{equation}{section}

\title[Ulrich bundles]{A K-theory obstruction to ranks of Ulrich bundles}

\author[A. Dhillon]{Ajneet Dhillon}
\email[Ajneet Dhillon]{adhill3@uwo.ca}

\author[B. Ramanathan]{Bhargavi Ramanathan}
\email[Bhargavi Ramanathan]{bramana@uwo.ca}

\author[J. Visscher]{Jaden Visscher}
\email[Jaden Visscher]{jvissch3@uwo.ca}

\begin{document}

\begin{abstract}
For a smooth projective variety $X\subset\mathbb P^N$, we construct a
torsion class in the Grothendieck group of its complement whose order
divides the rank of every Ulrich bundle on $X$. For a smooth hypersurface
of degree $D$ and dimension $m\geq1$ over a field of characteristic zero,
we show that the rank of every Ulrich bundle is divisible by
$\prod_{p\mid D}p^{\lfloor s/(p-1)\rfloor}$, where the product is over
primes and $s=\lfloor(m-1)/2\rfloor$. For even $D$ this implies the
Buchweitz--Greuel--Schreyer lower bound for Ulrich bundles. 
We also prove a  divisibility theorem for ranks of Ulrich bundles
on complete intersections. The last section obtains a corresponding divisibility for maximally
generated maximal Cohen--Macaulay modules on complete local hypersurfaces
with smooth projectivised tangent cone in characteristic zero.
\end{abstract}

\maketitle

\section{Introduction}

Let $X\subset\PP^{m+1}_{\CC}$ be a smooth hypersurface of dimension $m\geq1$
and degree $D\geq2$. The conjecture of Buchweitz, Greuel and Schreyer
predicts that every arithmetically Cohen--Macaulay bundle on $X$ of rank
less than $2^{\lfloor(m-1)/2\rfloor}$ is a direct sum of twists of
$\cO_X$ \cite[Conjecture~B]{BuchweitzGreuelSchreyer}.
In particular, it predicts that every nonzero Ulrich bundle $E$ on $X$
has rank
\[
 \rk(E)\geq 2^{\lfloor(m-1)/2\rfloor}.
\]
Here a bundle is Ulrich with respect to $\cO_X(1)$ if
$H^q(X,E(-j))=0$ for all $q$ and all $1\leq j\leq m$. For a general
hypersurface of dimension $m\geq3$ and sufficiently high degree,
the conjecture of Ravindra and Tripathi gives the stronger prediction
$\rk(E)\geq 2^{\lfloor(m+1)/2\rfloor}$ for such bundles
\cite[Conjecture~2]{RavindraTripathiRankThree}.

For every smooth hypersurface of even degree over a field of
characteristic zero, we prove the divisibility
\[
 2^{\lfloor(m-1)/2\rfloor}\mid\rk(E).
\]
In particular, the rank of every Ulrich bundle satisfies the
Buchweitz--Greuel--Schreyer inequality in this case. If $X$ is a very
general complex hypersurface of even degree $D\geq4$ and dimension
$m=2a\geq4$, we obtain $2^a\mid\rk(E)$. Since
$\lfloor(m+1)/2\rfloor=a$, this gives the inequality predicted by
Ravindra and Tripathi for Ulrich bundles on these hypersurfaces.

\subsection{The obstruction}

Let $i:X\hookrightarrow\PP^{m+c}_k$ be a smooth geometrically integral
projective variety of dimension $m$, codimension $c$ and degree
$\delta$, over a field $k$. Put $U=\PP^{m+c}_k\setminus X$ and
$y=1-[\cO_{\PP^{m+c}}(-1)]$. We use the class
\[
 \beta_X=(\delta y^c)|_U\in K_0(U).
\]
Its additive order $o_X$ is finite. For an Ulrich bundle $E$ of rank
$r$, comparison of Hilbert polynomials gives $[i_*E]=r\delta y^c$.
Since $i_*E$ is supported on $X$, restriction to $U$ gives
$r\beta_X=0$, hence $o_X\mid r$ (Theorem~\ref{thm:v2-rank}).
For a split quadric in characteristic different from two, $\beta_X$ is
$-2$ times the generator $[\cO_U(-1)]-1$ used by Dugger and Isaksen
in their computation of the Grothendieck group of the complement
\cite[Theorem~3.1]{DuggerIsaksen}. This was the starting point for this research.

To obtain divisors of $o_X$, we write $[i_*\cO_X]=y^cA_X(y)$, where
$A_X(T)\in\ZZ[T]$ has degree at most $m$ and constant term $\delta$
(Lemma~\ref{lem:v2-structure}). If $\nu\beta_X=0$, localisation gives
a class $\xi\in K_0(X)$ with $i_*\xi=\nu\delta y^c$. Over $\CC$,
under the hypotheses of Theorem~\ref{thm:v2-general}, Lemma~\ref{lem:v2-plane}
gives a continuous map $\PP^s_{\CC}\to X$. The pullback of $\xi$ is an
integral topological $K$-class on $\PP^s_{\CC}$. Its coordinates in the
standard basis are the coefficients of $\nu\delta/A_X(T)$ through degree
$s$, so these coefficients must be integers. For every such smooth
variety with $m\geq c$, Barth--Larsen, see \cite{Larsen}, gives the range
$s=\lfloor(m-c)/2\rfloor$, and the resulting divisibility holds over
every field of characteristic zero (Corollary~\ref{cor:v2-barth}).

\subsection{Complete intersections and hypersurfaces}

For a complete intersection of multidegree $\mathbf d=(d_1,\ldots,d_c)$,
the Koszul resolution expresses the coefficients of $\delta/A_X(T)$
through degree $m$ in terms of the defining degrees. For $D\geq1$, put
\[
 B_D(T)=\frac{D}{1+(1-T)+\cdots+(1-T)^{D-1}},\qquad
 \prod_{i=1}^c B_{d_i}(T)=\sum_{j\geq0}q_j(\mathbf d)T^j .
\]
Let $L_s(\mathbf d)$ be the smallest positive integer $L$ for which
$L q_j(\mathbf d)\in\ZZ$ for all $0\leq j\leq s$.

\begin{introtheorem}
Let $X\subset\PP^{m+c}_k$ be a smooth complete intersection of dimension
$m\geq1$, codimension $c\geq1$, multidegree $\mathbf d$ and degree
$\delta=\prod_i d_i$. Let $r$ be the rank of an Ulrich bundle on $X$.
\begin{enumerate}[label=\textup{(\roman*)}]
\item Over any field $k$, the order $o_X$ divides both $\delta^m$ and $r$.
\item If $\operatorname{char}k=0$ and $s=\lfloor(m-1)/2\rfloor$, then
$L_s(\mathbf d)\mid o_X\mid r$.
\item Suppose $k=\CC$ and $m=2a$. If the image of the rational cycle-class
map $\mathrm{CH}^a(X)\otimes\QQ\to H^{2a}(X,\QQ)$ is spanned by $h^a$,
where $h=c_1(\cO_X(1))$, then $L_a(\mathbf d)\mid o_X\mid r$.
\end{enumerate}
\end{introtheorem}

Weak Lefschetz accounts for the range in (ii). In degrees $2j<m$,
rational cohomology is generated by $h^j$, so the coefficient of $T^j$
is determined for every $j\leq\lfloor(m-1)/2\rfloor$. In even dimension
the extra hypothesis in (iii) gives the same conclusion for algebraic
classes in the middle degree. It allows us to use one more coefficient.

For a hypersurface the divisor has a closed formula. For $D\geq2$ put
\[
 M(D,s)=\prod_{\substack{p\ {\rm prime}\\p\mid D}}p^{\lfloor s/(p-1)\rfloor}.
\]

\begin{introcorollary}
Let $X\subset\PP^{m+1}_k$ be a smooth hypersurface of degree $D\geq2$
and dimension $m\geq1$, and let $r$ be an Ulrich rank on $X$.
\begin{enumerate}[label=\textup{(\roman*)}]
\item If $\operatorname{char}k=0$ and $s=\lfloor(m-1)/2\rfloor$, then
$M(D,s)\mid o_X\mid r$.
\item If $k=\CC$, $m=2a\geq4$, $D\geq3$ and $X$ is very general, then
$M(D,a)\mid o_X\mid r$.
\item If $\operatorname{char}k=0$ and $D$ is even, then
$2^{\lfloor(m-1)/2\rfloor}\mid r$. If $X$ is also a very general complex
hypersurface of even dimension $m=2a\geq4$ and even degree $D\geq4$,
then $2^a\mid r$.
\end{enumerate}
\end{introcorollary}

\subsection{Divisibility bounds}

Theorem~\ref{thm:v2-single} computes $L_s(D)=M(D,s)$ for a single
degree. In a product of the series $B_{d_i}$, the coefficient of $T^j$
is a sum, and terms with the same power of $p$ in their denominators
can cancel. For example, $B_2(T)=1+T/2+T^2/4+\cdots$, whereas
$B_2(T)^2=1+T+3T^2/4+\cdots$. For two quadrics the coefficient of $T$
therefore imposes no divisibility, while that of $T^2$ requires a
multiple of four.

Section~\ref{sec:v2-cancellation} bounds this cancellation for each
prime $p\mid\delta$. Let $t_p$ be the number of degrees $d_i$ divisible
by $p$, and let $Q_p$ be the smallest power of $p$ at least $t_p$,
allowing $Q_p=1$. Theorem~\ref{thm:v2-cancel} shows that the quotient
\[
 \frac{\prod_{p\mid\delta}p^{\lfloor s/(p-1)\rfloor}}{L_s(\mathbf d)}
 \quad\text{is an integer dividing}\quad
 \prod_{p\mid\delta}p^{Q_p-1}.
\]
The latter product is independent of $s$. Thus for fixed multidegree
of product $\delta>1$, the divisor $L_s(\mathbf d)$ grows exponentially
with $s$, and hence with the dimension when
$s=\lfloor(m-1)/2\rfloor$.

\subsection{Relationship with other bounds}

Ravindra and Tripathi proved that every Ulrich rank is even on a smooth
complex hypersurface of even degree and dimension at least three
\cite[Corollary~2]{RavindraTripathiRemarks}. On a very general complex
cubic fourfold, Kim and Schreyer proved that every Ulrich rank is
divisible by $3$ and at least $6$ \cite[Proposition~2.5]{KimSchreyer}.
Corollary~\ref{cor:v2-hyp}(ii) recovers the divisibility by $3$ in this case.
For smooth complex
hypersurfaces of degree $D\geq3$, Lopez, Raychaudhury and Takahashi
proved dimension-dependent lower bounds. In odd dimension $m\geq43$
their bound is $m-1$, and in even dimension $m\geq44$ it is $m-2$,
or $m$ for a very general hypersurface
\cite[Theorem~1]{LopezRaychaudhuryTakahashi}.
Corollary~\ref{cor:v2-hyp} gives an explicit divisor of every Ulrich
rank which grows exponentially in $m$ for each fixed $D\geq2$.

For smooth complex complete intersections of dimension at least five
and defining degrees at least two, Lopez and Raychaudhury exclude
Ulrich bundles of ranks one, two and three
\cite[Theorem~2]{LopezRaychaudhuryCI}. On a seven-dimensional
intersection of a quadric and a cubic, for example, $s=3$ and the two
degrees have distinct prime factors. Example~\ref{ex:v2-two-three}
gives $L_3(2,3)=2^3\cdot3=24$, so every Ulrich rank is divisible by $24$.

\subsection{The local case}

Let $R=k[[x_0,\ldots,x_n]]/(f)$ be a complete local hypersurface of
dimension $n\geq2$ and multiplicity $D\geq2$. If its projectivised
tangent cone is smooth,
Theorem~\ref{thm:v2-local} shows that for every maximally generated
maximal Cohen--Macaulay $R$-module of rank $r$, the associated graded
module defines an Ulrich bundle of rank $r$ on that cone.
The cone is a projective hypersurface of dimension $n-1$, so in characteristic zero
$M(D,\lfloor(n-2)/2\rfloor)\mid r$. For even $D$ this implies the local
Buchweitz--Greuel--Schreyer bound for these modules. With a singular
projectivised tangent cone the divisibility can fail even for an
isolated singularity (Example~\ref{ex:v2-local-singular}).

\subsection{Limitations of the obstruction}

On a smooth complex hypersurface of degree $D$ and dimension $2a+1$,
the Ulrich condition determines the Chern character that a bundle of
rank $r$ would have. For each positive integer $r$, this prescribed
character comes from an integral topological $K$-class if and only
if $M(D,a)\mid r$ (Theorem~\ref{thm:v2-odd-exhaustion}). Global generation imposes a
further restriction. On a cubic ninefold, for example, $M(3,4)=9$,
so rank nine passes the integrality test. The computed ninth Chern
class at that rank has degree $-390$, while the top Chern class of a
globally generated bundle of rank nine has nonnegative degree.
Consequently every nonzero Ulrich bundle on a smooth complex cubic
ninefold has rank at least $18$ (Proposition~\ref{prop:v2-odd-ranks}).

\section*{Acknowledgments}

The first named author would  like to thank Roya Beheshti, Angelo Felice Lopez,
Debaditya Raychaudhury, G. V. Ravindra (Ravindra Girivaru), and Amit Tripathi for helpful conversations.

This material is partially based upon work supported by the National Science Foundation under Grant No. DMS-1929284
while the first named author was in residence at the Institute for Computational and Experimental Research in Mathematics
in Providence, RI, during the “Noether-Lefschetz Theory in Higher Codimensions” Collaborate@ICERM program.

The first named author is supported by the NSERC grant RGPIN-2026-06953.

\section*{AI Declaration}

The authors developed the initial ideas and used ChatGPT Astra 6.1 to
perform calculations, find references, and improve the bounds. After
the first draft, we used AI tool (Astra 6.1) to check the mathematics, revise the
exposition, and correct grammar and spelling. The authors have verified
the mathematical statements and take full responsibility for the paper.

\section*{Notation}

\noindent\begin{minipage}{\linewidth}
Let $i:X\hookrightarrow\PP^N_k$ be the given embedding. We write
$m=\dim X$, $c=N-m$, and $\delta=\deg X$. For an Ulrich bundle $E$ on
$X$, put $r=\rk E$.

\medskip
\renewcommand{\arraystretch}{1.15}
\noindent\begin{tabular}{@{}p{.22\linewidth}
  >{\raggedright\arraybackslash}p{\dimexpr.78\linewidth-2\tabcolsep\relax}@{}}
\toprule
Symbol & Meaning \\
\midrule
$U,\ j$ & $U=\PP^N_k\setminus X$, with inclusion $j:U\hookrightarrow\PP^N_k$. \\
$H,\ h$ & $H=c_1(\cO_{\PP^N}(1))$ is the ambient hyperplane class and
  $h=i^*H=c_1(\cO_X(1))$ is its restriction to $X$. \\
$K_0,\ KU^0$ & The Grothendieck group of algebraic vector bundles and the
  degree-zero complex topological $K$-group, respectively. \\
$y$ & The class $1-[\cO_{\PP^N_k}(-1)]$ in $K_0(\PP^N_k)$. \\
$\beta_X,\ o_X$ & $\beta_X=j^*(\delta y^c)\in K_0(U)$, with additive order $o_X$. \\
\addlinespace
$T,\ [T^j]F(T)$ & $T$ is a formal variable and $[T^j]F(T)$ is the
  coefficient of $T^j$ in $F(T)$. \\
$A_X(T)$ & The unique polynomial in $\ZZ[T]$ of degree at most $m$ with
  $[i_*\cO_X]=y^cA_X(y)$. Its constant term is $\delta$. \\
$\mathbf d,\ D$ & $\mathbf d=(d_1,\ldots,d_c)$ is the multidegree of a complete
  intersection, so $\delta=\prod_i d_i$. For a hypersurface, $D$ denotes its degree. \\
$S_D(T),\ B_D(T)$ & $S_D(T)=\sum_{v=0}^{D-1}(1-T)^v$ and $B_D(T)=D/S_D(T)$. \\
$q_j(\mathbf d)$ & $[T^j]\prod_{i=1}^c B_{d_i}(T)$. For a hypersurface we write $q_j(D)$. \\
$L_s(\mathbf d)$ & The least common denominator of $q_0(\mathbf d),\ldots,q_s(\mathbf d)$,
  where $s$ is the truncation order. \\
$M(D,s)$ & $\prod_{p\mid D}p^{\lfloor s/(p-1)\rfloor}$, over prime divisors $p$
  of $D$. For a hypersurface, $L_s(D)=M(D,s)$. \\
\bottomrule
\end{tabular}
\end{minipage}\par

\section{The obstruction}
\label{sec:v2-obstruction}

Let $k$ be a field and let $i:X\hookrightarrow\PP^N_k$ be a smooth
geometrically integral projective variety. Write $m=\dim X$, $c=N-m$,
and $\delta=\deg X$, where the degree is taken in the given embedding.
Put $U=\PP^N_k\setminus X$ and write $j:U\hookrightarrow\PP^N_k$ for
the inclusion. We first construct a torsion class on $U$ whose order divides
every Ulrich rank on $X$. We then use the topology of $X$ over $\CC$ to
find divisors of that order.

\subsection{Ulrich bundles and the Hilbert polynomial}

\begin{definition}
A vector bundle $E$ on $X$ is \emph{Ulrich} with respect to $\cO_X(1)$
if
\[
 H^q(X,E(-a))=0\qquad(0\leq q\leq m,\quad 1\leq a\leq m).
\]
Here $E(t)=E\otimes\cO_X(t)$ for $t\in\ZZ$.
\end{definition}

We use two standard consequences of the Ulrich criterion
\cite[Theorem~2.3]{Beauville}, \cite[Proposition~2.1]{EisenbudSchreyer}.
An Ulrich bundle is globally generated, and $i_*E$ has a linear resolution
over $\PP^N_k$, with terms that are direct sums of $\cO_{\PP^N}(-b)$
in homological degree $b$. Conversely, such a resolution of length $c$
implies the Ulrich vanishings. The criterion can be checked after
extension of the ground field, since coherent cohomology commutes with
field extension and minimal graded free resolutions remain minimal after
extension of scalars.

For a coherent sheaf $F$ on $\PP^N_k$, we write $P_F$ for its Hilbert
polynomial. For each integer $t$, with $F(t)=F\otimes\cO_{\PP^N_k}(t)$, we have
\[
 P_F(t)=\chi(\PP^N_k,F(t))
       =\sum_{q=0}^N(-1)^q\dim_k H^q(\PP^N_k,F(t)).
\]
For a coherent sheaf $E$ on $X$, we write $P_E=P_{i_*E}$, so that
$P_E(t)=\chi(X,E(t))$. In particular, $P_X=P_{\cO_X}$ is the Hilbert
polynomial of $X$ in this embedding.

\begin{lemma}
\label{lem:v2-hilbert}
If $E$ is an Ulrich bundle of rank $r$, its Hilbert polynomial is
\[
 P_E(t)=r\delta\binom{t+m}{m}.
\]
\end{lemma}

\begin{proof}
For a vector bundle of rank
$r$ the leading coefficient of the Hilbert polynomial is $r\delta/m!$ and this 
polynomial has degree $m$. 

For $1\leq a\leq m$, the defining vanishings give
\[
 P_E(-a)=\chi(X,E(-a))
        =\sum_{q=0}^m(-1)^q\dim_k H^q(X,E(-a))=0.
\]
The $m$ distinct roots determine the polynomial up to its leading
coefficient. Thus
\[
 P_E(t)=\frac{r\delta}{m!}\prod_{a=1}^m(t+a)
       =r\delta\binom{t+m}{m}.
\]
\end{proof}

\subsection{The class on the complement}

Write $K_0$ for the Grothendieck group of vector bundles, with
multiplication induced by tensor product. On a regular
quasi-projective scheme, a coherent sheaf represents a class
in $K_0$ by taking the alternating sum of a finite locally free resolution
\cite[Theorem~II.8.2]{Weibel}.
In particular the pushforward $i_*$ is defined on $K_0(X)$. On $\PP^N_k$ put
\[
 y=1-[\cO_{\PP^N_k}(-1)].
\]
The projective bundle formula gives
\begin{equation}
 K_0(\PP^N_k)=\ZZ[y]/(y^{N+1}).
 \label{eq:v2-projective}
\end{equation}
In particular $1,y,\ldots,y^N$ form a $\ZZ$-basis
\cite[Corollary~II.8.6]{Weibel}.

Since $\chi$ is additive in short exact sequences, the Hilbert polynomial
of a coherent sheaf $F$ depends only on its class $[F]\in K_0(\PP^N_k)$.

\begin{lemma}
\label{lem:v2-structure}
There is a unique polynomial $A_X(T)\in\ZZ[T]$ of degree at most $m$
such that
\[
 [i_*\cO_X]=y^c A_X(y),\qquad A_X(0)=\delta.
\]
The Hilbert polynomial of $X$ determines all the coefficients of $A_X$.
\end{lemma}

\begin{proof}
For $0\leq b\leq N$, a linear subspace $\PP^{N-b}_k$ is cut out by
$b$ independent linear forms. Taking the alternating sum of its Koszul
resolution gives
\[
 [\cO_{\PP^{N-b}_k}]
 =\sum_{a=0}^b(-1)^a\binom ba[\cO_{\PP^N_k}(-a)]
 =(1-[\cO_{\PP^N_k}(-1)])^b=y^b.
\]
Thus the Hilbert polynomial of $y^b$ is $\binom{t+N-b}{N-b}$. These
polynomials have distinct degrees $N,N-1,\ldots,0$, so they are linearly
independent. Two classes in $K_0(\PP^N_k)$ with the same Hilbert polynomial
are therefore equal.

Write $[i_*\cO_X]=\sum_{b=0}^N u_b y^b$ in the basis
\eqref{eq:v2-projective}. Additivity of the Hilbert polynomial gives
\[
 P_X(t)=\sum_{b=0}^N u_b\binom{t+N-b}{N-b}.
\]
We show by induction on $b$ that $u_b=0$ for $0\leq b<c$.
Fix such a $b$ and suppose that $u_j=0$ for every $j<b$.
For $b=0$ this assumption is empty. Every term with index $j>b$
has degree at most $N-j<N-b$. Thus the coefficient of $t^{N-b}$
on the right is $u_b/(N-b)!$. On the left this coefficient is zero,
since $N-b>N-c=m=\deg P_X$. Hence $u_b=0$, as claimed.

Comparing coefficients gives
$u_c/m!=\delta/m!$. We therefore have
\[
 [i_*\cO_X]=\sum_{b=c}^N u_b y^b
           =y^c\sum_{a=0}^m u_{c+a}y^a .
\]
Consequently $A_X(T)=\sum_{a=0}^m u_{c+a}T^a$ has the required
properties. Its coefficients are unique because
$y^c,y^{c+1},\ldots,y^{c+m}=y^N$ are linearly independent.
\end{proof}

\begin{theorem}
\label{thm:v2-rank}
Over any field, the class $\beta_X=j^*(\delta y^c)\in K_0(U)$ has finite
additive order $o_X$ dividing $\delta^m$. For every Ulrich bundle $E$ of
rank $r$,
\[
 [i_*E]=r\delta y^c\ \text{in }K_0(\PP^N_k),\qquad o_X\mid r.
\]
We take the order of the zero class to be $1$.
\end{theorem}

\begin{proof}
Use $y$ also for $j^*y$. Write $A_X(T)=\delta+TR(T)$ with
$R(T)\in\ZZ[T]$. Since $i_*\cO_X$ is supported on $X$, its restriction
to $U$ is zero. Lemma~\ref{lem:v2-structure} therefore gives
\[
 0=y^c(\delta+yR(y)),\qquad \delta y^c=-y^{c+1}R(y)
 \quad\text{in }K_0(U).
\]
Multiplying the second equality by $y^a$ shows that
$\delta y^{c+a}=-y^{c+a+1}R(y)$ for each $a\geq0$. Induction now gives
$\delta^a y^c=(-1)^a y^{c+a}R(y)^a$. Taking $a=m+1$ and using
$c+m+1=N+1$ yields
\[
 \delta^m\beta_X=\delta^{m+1}y^c
 =(-1)^{m+1}y^{N+1}R(y)^{m+1}=0.
\]

By Lemma~\ref{lem:v2-hilbert}, $i_*E$ has the same Hilbert polynomial
as $r\delta$ copies of $\cO_{\PP^m_k}$. The basis computation in
Lemma~\ref{lem:v2-structure} then gives $[i_*E]=r\delta y^c$.
Restriction to $U$ gives $0=j^*[i_*E]=r\beta_X$, as asserted.
\end{proof}

For a split quadric over a field of characteristic different from two,
$c=1$ and $\delta=2$. In this case
\[
 \beta_X=2j^*y=-2\bigl([\cO_U(-1)]-1\bigr).
\]
Dugger and Isaksen identify $[\cO_U(-1)]-1$ as the generator of the
reduced Grothendieck group of this complement
\cite[Theorem~3.1]{DuggerIsaksen}.

Localisation for coherent sheaves on the three regular schemes in question
gives the exact sequence \cite[II, Application~6.4.2]{Weibel}
\[
 K_0(X)\xrightarrow{i_*}K_0(\PP^N_k)\xrightarrow{j^*}K_0(U)\longrightarrow0.
\]
It follows that
\begin{equation}
 \nu\beta_X=0
 \quad\Longleftrightarrow\quad
 i_*\xi=\nu\delta y^c\ \text{for some }\xi\in K_0(X).
 \label{eq:v2-lift}
\end{equation}
For $\nu=r$, the class of an Ulrich bundle is one possible choice of
$\xi$. For a general annihilator, $\xi$ need not come from an Ulrich bundle. 

\subsection{A continuous map from projective space}

Work for now over $\CC$.  Set
\[
 H=c_1(\cO_{\PP^N}(1))\quad\text{and}\quad h=i^*H.
\]

To test integrality on $\PP^s_{\CC}$, we need a continuous map
$\PP^s_{\CC}\to X$ whose composite with $i$ is homotopic to a linear
inclusion. Libgober and Wood construct such a map when $X$ is a smooth
complete intersection of complex dimension $2s>2$
\cite[proof of Theorem~2.1, p.~640]{LibgoberWood}. For hypersurfaces,
Le Potier and B\u{a}nic\u{a} start with a linear space on a Fermat
hypersurface and transport it to $X$ by a diffeomorphism preserving
the hyperplane class \cite[Theorem~3.3 and pp.~286--287]{LePotierBanica}.
Here we obtain the required map by deforming the linear inclusion
into $X$ one cell at a time, using Hatcher's compression lemma
\cite[Lemma~4.6]{HatcherAT}.

\begin{lemma}
\label{lem:v2-plane}
Let $0\leq s\leq m$. Suppose
$\pi_q(\PP^N_{\CC},X)=0$ for $1\leq q\leq 2s$.
For a linear inclusion $\lambda:\PP^s_{\CC}\hookrightarrow\PP^N_{\CC}$,
there is a continuous map $\varphi:\PP^s_{\CC}\to X$ such that
$i\circ\varphi$ is homotopic to $\lambda$. In particular,
\[
 \varphi^*\cO_X(-1)^{\rm an}\simeq \cO_{\PP^s}(-1)^{\rm an},
 \qquad \varphi^*h=c_1(\cO_{\PP^s}(1)).
\]
\end{lemma}

\begin{proof}
We deform $\lambda$ one cell at a time. The filtration
$\PP^0\subset\PP^1\subset\cdots\subset\PP^s$ attaches one disk
$D^{2a}$ to $\PP^{a-1}$ to obtain $\PP^a$. Concretely, take the unit
ball in $\CC^a$. Its characteristic map is
\[
 (w_1,\ldots,w_a)\longmapsto
 [w_1:\cdots:w_a:\sqrt{1-\|w\|^2}]\in\PP^a.
\]
On the boundary sphere the last coordinate is zero, so the attaching
map is $w\mapsto[w]\in\PP^{a-1}$ \cite[Example~0.6]{HatcherAT}.

First move $\lambda(\PP^0)$ along a path in $\PP^N$ to a point of $X$.
The inclusion of a cell subcomplex has the homotopy extension property
\cite[Proposition~0.16]{HatcherAT}. The path therefore extends to a
homotopy of the map on all of $\PP^s$. This proves the claim if $s=0$.

Suppose the current map carries $\PP^{a-1}$ into $X$. Its restriction
to the next characteristic disk is a map of pairs
\[
 (D^{2a},S^{2a-1})\longrightarrow(\PP^N,X).
\]
Since $2a\leq2s$, the relative homotopy group in degree $2a$ vanishes.
We may use the image of any boundary point as basepoint since $X$ is
path-connected. Thus the disk can be deformed into $X$ while keeping its boundary
fixed \cite[\S4.1, pp.~343--344]{HatcherAT}. This deformation agrees on
the attaching sphere with the constant homotopy on $\PP^{a-1}$.
The two homotopies glue on $\PP^a$, and the homotopy extension property
extends the result to $\PP^s$. Its endpoint now carries $\PP^a$ into $X$.
After $s$ steps, the endpoint has image in $X$. It defines $\varphi$,
and the homotopy we have constructed gives $i\circ\varphi\simeq\lambda$
in the diagram
\[
 \begin{tikzcd}[column sep=small]
  & X \arrow[dr,"i"] & \\
  \PP^s_{\CC}\arrow[ur,"\varphi"]\arrow[rr,"\lambda"'] && \PP^N_{\CC}
 \end{tikzcd}
\]
Homotopic maps pull back a topological vector bundle to isomorphic
bundles \cite[Theorem~1.6]{Hatcher}. Hence
\[
 \varphi^*\cO_X(-1)^{\rm an}
 =(i\circ\varphi)^*\cO_{\PP^N}(-1)^{\rm an}
 \simeq\lambda^*\cO_{\PP^N}(-1)^{\rm an}
 \simeq\cO_{\PP^s}(-1)^{\rm an}.
\]
Taking duals and first Chern classes gives the last assertion.
\end{proof}

\subsection{Divisibility constraints on ranks of Ulrich bundles.}

Recall that 
\[
 H=c_1(\cO_{\PP^N}(1))\quad\text{and}\quad h=i^*H.
\]

For $0\leq b\leq m$, let $\mathrm{cl}:\mathrm{CH}^b(X)\otimes\QQ
\to H^{2b}(X,\QQ)$ be the cycle-class map. The class $h^b$ belongs to
its image. For an integer $0\leq s\leq m$, we say that $X$ satisfies
$\mathrm{WL}_s$ if
\begin{equation}
 \operatorname{im}\bigl(\mathrm{cl}:\mathrm{CH}^b(X)\otimes\QQ
             \longrightarrow H^{2b}(X,\QQ)\bigr)=\QQ h^b
 \qquad(0\leq b\leq s).
 \label{eq:v2-algebraic}
\end{equation}

For an even rational cohomology class $\alpha$ on $X$, write $\alpha_i$ for its
component in $H^{2i}(X,\QQ)$. In particular, for $x\in K_0(X)\otimes\QQ$,
$\ch(x)_i$ denotes the degree-$2i$ component of its rational Chern
character after applying the cycle-class map.

\begin{lemma}
\label{lem:v2-character}
Let $0\leq s\leq m$ and assume that $X$ satisfies $\mathrm{WL}_s$.
Let $i_*\xi=\nu\delta y^c$ as in \eqref{eq:v2-lift}. Then for each
$0\leq j\leq s$ we have
\[
 \ch(\xi)_j=\left(\frac{\nu\delta}{A_X(1-e^{-h})}\right)_j
 \quad\text{in }H^{2j}(X,\QQ).
\]
\end{lemma}

\begin{proof}
Since $A_X(0)=\delta$, the series $\nu\delta/A_X(T)$ belongs to
$\QQ[[T]]$. Since $y^{N+1}=0$, evaluation at $y$ in
$K_0(\PP^N)\otimes\QQ$ uses only the first $N+1$ coefficients. Consider
the rational algebraic class
\[
 \eta=\xi-i^*\!\left(\frac{\nu\delta}{A_X(y)}\right)\in K_0(X)\otimes\QQ.
\]
The projection formula and Lemma~\ref{lem:v2-structure} give
\begin{align*}
 i_*\eta
 &=i_*\xi-\frac{\nu\delta}{A_X(y)}[i_*\cO_X]\\
 &=\nu\delta y^c-\frac{\nu\delta}{A_X(y)}\,y^cA_X(y)=0.
\end{align*}

Let $\mathcal N$ be the normal bundle of $X$ in $\PP^N$.
Grothendieck--Riemann--Roch for $i$ \cite[\S15.2]{Fulton} gives
\[
 \ch(i_*\eta)\td(T_{\PP^N})=i_*(\ch(\eta)\td(T_X)).
\]
The normal sequence gives $i^*\td(T_{\PP^N})=\td(T_X)\td(\mathcal N)$.
The Todd classes have constant term one. Multiplying by
$\td(T_{\PP^N})^{-1}$ and applying the projection formula therefore yields
\[
 0=\ch(i_*\eta)=i_*\bigl(\ch(\eta)\td(\mathcal N)^{-1}\bigr).
\]
We prove by induction on $j$ that $\ch(\eta)_j=0$ for $0\leq j\leq s$.
Since $i_*$ raises cohomological degree by $2c$, the component of the
last equality in degree $2(c+j)$ is
\[
 0=i_*\!\left(\sum_{a=0}^j
       \ch(\eta)_a\,\bigl(\td(\mathcal N)^{-1}\bigr)_{j-a}\right).
\]
The term with $a=j$ is $\ch(\eta)_j$, since the degree-zero component
of $\td(\mathcal N)^{-1}$ is $1$. For $j=0$ this is the only term.
For $j>0$ all terms with $a<j$ vanish by induction. Thus
$i_*(\ch(\eta)_j)=0$.

The class $\ch(\eta)_j$ is algebraic because it is a rational polynomial
in the Chern classes of algebraic bundles. Since $j\leq s$ and $X$ satisfies
$\mathrm{WL}_s$, it follows that $\ch(\eta)_j\in\QQ h^j$.
The pushforward is injective on $\QQ j^j$. Indeed,
$i_*1=\delta H^c$ since $X$ has degree $\delta$, and hence
\[
 i_*h^j=H^j\,i_*1=\delta H^{c+j}\ne0
 \qquad(c+j\leq c+m=N).
\]
It follows that $\ch(\eta)_j=0$, completing the induction.

Finally, $\ch(i^*y)=1-\ch(\cO_X(-1))=1-e^{-h}$. Taking the degree-$2j$
component in the definition of $\eta$ now gives
\[
 0=\ch(\eta)_j
  =\ch(\xi)_j-\left(\frac{\nu\delta}{A_X(1-e^{-h})}\right)_j
 \qquad(0\leq j\leq s).
\]
\end{proof}

\begin{theorem}
\label{thm:v2-general}
Let $X\subset\PP^N_{\CC}$ be as above, and let $0\leq s\leq m$.
Assume that $X$ satisfies $\mathrm{WL}_s$ and that
$\pi_q(\PP^N_{\CC},X)=0$ for $1\leq q\leq2s$. If $\nu\beta_X=0$, then every coefficient
of $\nu\delta/A_X(T)$ through degree $s$ is an integer. In particular
this holds for $\nu=o_X$ and for the rank of every Ulrich bundle on $X$.
\end{theorem}

\begin{proof}
Choose $\xi$ as in \eqref{eq:v2-lift} and the continuous map $\varphi$
of Lemma~\ref{lem:v2-plane}. Write $\xi^{\rm an}$ for the image of $\xi$
under the analytification map $K_0(X)\to KU^0(X^{\rm an})$.
On $\PP^s_{\CC}$ put $t=c_1(\cO(1))$ and $z=1-[\cO(-1)^{\rm an}]$.
To see how the class pulls back, write
\[
 \frac{\nu\delta}{A_X(1-e^{-u})}=\sum_{b\geq0}a_bu^b .
\]
Lemma~\ref{lem:v2-character} gives $\ch(\xi)_b=a_bh^b$ for $0\leq b\leq s$.
Higher components pull back to zero because $\PP^s$ has real dimension
$2s$. Naturality of the Chern character and $\varphi^*h=t$ now give
\begin{align*}
 \ch_{\rm top}(\varphi^*\xi^{\rm an})
 &=\sum_{b=0}^s\varphi^*\bigl(\ch(\xi)_b\bigr)
   =\sum_{b=0}^s a_b\varphi^*(h^b)\\
 &=\sum_{b=0}^s a_b t^b
   =\frac{\nu\delta}{A_X(1-e^{-t})}.
\end{align*}
The last equality holds because $t^{s+1}=0$. Since
$\ch_{\rm top}(z)=1-e^{-t}$, the right side is also
$\ch_{\rm top}\bigl(\nu\delta/A_X(z)\bigr)$.

Topological $K$-theory gives $KU^0(\PP^s_{\CC})=\ZZ[z]/(z^{s+1})$
\cite[Proposition~2.24]{Hatcher}. In the bases $1,z,\ldots,z^s$ and
$1,t,\ldots,t^s$, the matrix of the rational topological Chern character
\[
 \ch_{\rm top}\colon KU^0(\PP^s_{\CC})\otimes\QQ
 \longrightarrow H^{\mathrm{even}}(\PP^s_{\CC},\QQ)
\]
is triangular with diagonal entries one, since
$\ch_{\rm top}(z^b)=(1-e^{-t})^b=t^b+\text{terms of higher degree}$.
It follows that $\ch_{\rm top}$ is injective and hence
\[
 \varphi^*\xi^{\rm an}=\frac{\nu\delta}{A_X(z)}
 \quad\text{in }KU^0(\PP^s_{\CC})\otimes\QQ.
\]
The class on the left is integral. Its coefficients in the integral
basis $1,z,\ldots,z^s$ are exactly the coefficients
of $T^0,\ldots,T^s$ in $\nu\delta/A_X(T)$.
\end{proof}

\begin{lemma}
\label{lem:v2-descent}
Let $k$ have characteristic zero, and suppose $\nu\beta_X=0$. There is
a finitely generated subfield $k_0\subset k$ over $\QQ$ and a smooth
geometrically integral model $X_0\subset\PP^N_{k_0}$ of $X$ such that,
for any embedding $k_0\hookrightarrow\CC$, its complex base change
satisfies
\[
 \nu\beta_{X_{\CC}}=0,\qquad A_{X_{\CC}}(T)=A_X(T).
\]
If $X$ is a complete intersection, the model can be taken to be a
complete intersection of the same multidegree.
\end{lemma}

\begin{proof}
This is a standard descent argument. The equations of $X$ and the bundles
representing $\xi$ in \eqref{eq:v2-lift} descend to a finitely generated
subfield $k_0\subset k$ over $\QQ$. Smoothness and geometric integrality
descend as well. For a complete intersection, we take the same defining
regular sequence. Hilbert polynomials are preserved under field extension
and determine classes in $K_0(\PP^N)$ by Lemma~\ref{lem:v2-structure}.
Thus $i_*\xi=\nu\delta y^c$ holds over $k_0$ and after any embedding
$k_0\hookrightarrow\CC$. By \eqref{eq:v2-lift}, $\nu\beta_{X_{\CC}}=0$,
and the common Hilbert polynomial gives $A_{X_{\CC}}=A_X$.
\end{proof}

\begin{corollary}
\label{cor:v2-barth}
Let $k$ have characteristic zero and $m\geq c$. For every annihilator
$\nu$ of $\beta_X$, the coefficients of $\nu\delta/A_X(T)$ are
integers through degree $\lfloor(m-c)/2\rfloor$. 
\end{corollary}

\begin{proof}
By Lemma~\ref{lem:v2-descent} it suffices to treat $k=\CC$. The
Barth--Larsen theorem \cite{Larsen} gives
\[
 \pi_q(\PP^N,X)=0 \quad(1\leq q\leq 2m-N+1),\qquad
 H^q(\PP^N,\QQ)\xrightarrow{\ \sim\ }H^q(X,\QQ)
                    \quad(q\leq 2m-N).
\]
Since $N=m+c$, we have $2m-N=m-c$. Set $s=\lfloor(m-c)/2\rfloor$.
Then $2s\leq m-c$. For $b\leq s$ the isomorphism on cohomology sends
$H^b$ to $h^b$ and gives $H^{2b}(X,\QQ)=\QQ h^b$.
Since $h^b$ is algebraic, the cycle-class image is exactly $\QQ h^b$
for each $b\leq s$. Hence $X$ satisfies $\mathrm{WL}_s$. The relative
homotopy groups also vanish through degree $2s$, so Theorem~\ref{thm:v2-general} applies.
\end{proof}

\begin{example}
\label{ex:v2-spinor}
Let $V$ be a ten-dimensional complex vector space with a nondegenerate
quadratic form. The variety of five-dimensional subspaces on which the
form vanishes has two connected components. Either component $X$ is
called the spinor tenfold. Its half-spin embedding has $m=10$, $N=15$
and $c=5$ \cite[\S2.A--B]{ManivelSpinor}.

Write $L=[\cO_{\PP^{15}}(-1)]=1-y$. The free resolution of $i_*\cO_X$
in \cite[\S2.B, (1)]{ManivelSpinor} has twists $0,2,3,5,6,8$ with
multiplicities $1,10,16,16,10,1$. Its alternating sum gives
\begin{align*}
 [i_*\cO_X]
 &=1-10L^2+16L^3-16L^5+10L^6-L^8\\
 &=1-10(1-y)^2+16(1-y)^3-16(1-y)^5+10(1-y)^6-(1-y)^8\\
 &=12y^5-18y^6+8y^7-y^8.
\end{align*}
Thus $A_X(T)=12-18T+8T^2-T^3$ and $\delta=A_X(0)=12$. Here
$s=\lfloor(10-5)/2\rfloor=2$, so the Barth--Larsen argument in
Corollary~\ref{cor:v2-barth} gives $\mathrm{WL}_2$ for $X$. Write
$12/A_X(T)=1+b_1T+b_2T^2+O(T^3)$. Multiplying by $A_X(T)$ and
comparing coefficients gives
\[
 12b_1-18=0,\qquad 12b_2-18b_1+8=0,\qquad
 b_1=\frac32,\qquad b_2=\frac{27-8}{12}=\frac{19}{12}.
\]
By Corollary~\ref{cor:v2-barth}, $19o_X/12$ is integral. Since
$\gcd(19,12)=1$, we obtain $12\mid o_X\mid r$ for every Ulrich rank $r$.
\end{example}

\section{Complete intersections and hypersurfaces}
\label{sec:v2-ci}

Let $X\subset\PP^{m+c}_k$ be a smooth complete intersection of
dimension $m\geq1$ and codimension $c\geq1$. Write $d_1,\ldots,d_c$
for the positive degrees of its defining equations and put
$\delta=\prod_{i=1}^c d_i$. This product is the degree of $X$ by
B\'ezout's theorem. A positive-dimensional projective complete
intersection is geometrically connected. For instance, over an algebraic
closure its Koszul resolution and the vanishing of the intermediate
cohomology of $\cO_{\PP^{m+c}}(t)$ give
$H^0(X_{\bar k},\cO_{X_{\bar k}})=\bar k$. 

\subsection{Complete intersections.}
\label{subsec:v2-complete-intersections}

For every positive integer $D$, define
\begin{equation}
 S_D(T)=\frac{1-(1-T)^D}{T}=\sum_{v=0}^{D-1}(1-T)^v,\qquad
 B_D(T)=\frac{D}{S_D(T)}\in\QQ[[T]].
 \label{eq:v2-B}
\end{equation}
The finite sum gives $S_D(0)=D$, so $B_D(0)=1$. In particular $B_1=1$.
For $\mathbf d=(d_1,\ldots,d_c)$ define $q_b(\mathbf d)$ by
\[
 \prod_{i=1}^c B_{d_i}(T)=\sum_{b\geq0}q_b(\mathbf d)T^b.
\]
For $s\geq0$, let $L_s(\mathbf d)$ be the smallest positive integer
$\ell$ for which $\ell q_b(\mathbf d)\in\ZZ$ whenever $0\leq b\leq s$.
For a single degree we write $q_b(D)$ and $L_s(D)$.

\begin{lemma}
\label{lem:v2-koszul}
For a complete intersection of multidegree $\mathbf d$ over any field,
\[
 A_X(T)\equiv\prod_{i=1}^c S_{d_i}(T)\pmod {T^{m+1}},\qquad
 \frac{\delta}{A_X(T)}
    \equiv\prod_{i=1}^c B_{d_i}(T)\pmod {T^{m+1}}.
\]
\end{lemma}

\begin{proof}
Let $L=[\cO_{\PP^{m+c}}(-1)]$. The defining equations for $X$ form a regular
sequence, so their Koszul complex resolves $i_*\cO_X$. The term for a
subset $I\subseteq\{1,\ldots,c\}$ represents the class
$L^{\sum_{i\in I}d_i}$ with sign $(-1)^{|I|}$. Taking the alternating
sum gives
\begin{align*}
 [i_*\cO_X]
 &=\sum_{I\subseteq\{1,\ldots,c\}}(-1)^{|I|}L^{\sum_{i\in I}d_i}
   =\prod_{i=1}^c(1-L^{d_i})\\
 &=\prod_{i=1}^c\bigl(1-(1-y)^{d_i}\bigr)
   =y^c\prod_{i=1}^c S_{d_i}(y).
\end{align*}
By Lemma~\ref{lem:v2-structure} this is $y^cA_X(y)$.
Comparing the coefficients of $y^c,\ldots,y^{c+m}$
gives the first congruence.
Both sides have constant term $\delta$, which is
invertible in $\QQ$. Taking reciprocals modulo $T^{m+1}$ and multiplying
by $\delta=\prod_i d_i$ gives the second congruence.
\end{proof}

\subsection{Weak Lefschetz.}

\begin{lemma}
\label{lem:v2-ci-range}
Let $X$ be a smooth complex complete intersection as above. The two
hypotheses of Theorem~\ref{thm:v2-general} hold for
$s=\lfloor(m-1)/2\rfloor$. If $m=2a$ and the image of the rational
cycle-class map in degree $2a$ is $\QQ h^a$, they also hold for $s=a$.
\end{lemma}

\begin{proof}
The homotopy form of weak Lefschetz for a complete intersection gives
$\pi_q(\PP^{m+c},X)=0$ for $1\leq q\leq m$
\cite[Lemma~6.1]{Kato}. In cohomology the restriction
$H^q(\PP^{m+c},\QQ)\to H^q(X,\QQ)$ is an isomorphism for $q<m$
\cite[\S3.1]{Lazarsfeld}. Consequently
\[
       H^{2b}(X,\QQ)=\QQ h^b \qquad(2b<m).
\]
For $s=\lfloor(m-1)/2\rfloor$, every $b\leq s$ satisfies $2b<m$.
Since $h^b$ is algebraic, $X$ satisfies $\mathrm{WL}_s$ in this range.
When $m=2a$, the same calculation covers $b<a$, and the additional
cycle-class hypothesis covers $b=a$. Thus $X$ satisfies $\mathrm{WL}_a$,
and the relative homotopy groups already vanish through degree $2a$.
\end{proof}

\begin{theorem}
\label{thm:v2-ci}
Let $X\subset\PP^{m+c}_k$ be a smooth complete intersection as above.
Let $r$ be the rank of an Ulrich bundle on $X$.
\begin{enumerate}[label=\textup{(\roman*)}]
\item Over any field $k$, the class $\beta_X$ has order $o_X$ dividing
both $\delta^m$ and $r$.
\item If $\operatorname{char}k=0$ and $s=\lfloor(m-1)/2\rfloor$, then
$L_s(\mathbf d)\mid o_X\mid r$.
\item If $k=\CC$, $m=2a$, and
$\operatorname{im}(\mathrm{CH}^a(X)\otimes\QQ\to H^{2a}(X,\QQ))=\QQ h^a$,
then $L_a(\mathbf d)\mid o_X\mid r$.
\end{enumerate}
\end{theorem}

\begin{proof}
Part (i) is Theorem~\ref{thm:v2-rank}. Over $\CC$, let $\nu$ be
any annihilator of $\beta_X$ and take $s$ in one of the ranges in
Lemma~\ref{lem:v2-ci-range}. Theorem~\ref{thm:v2-general} makes the
coefficients of $\nu\delta/A_X(T)$ integral through degree $s$.
Since $s\leq m$, Lemma~\ref{lem:v2-koszul} identifies the coefficients by the congruence
\[
 \frac{\nu\delta}{A_X(T)}
   \equiv\nu\prod_i B_{d_i}(T)
   \equiv\sum_{b=0}^s\nu q_b(\mathbf d)T^b \pmod{T^{s+1}}.
\]
The integers $\nu$ making all these coefficients integral form a
subgroup of $\ZZ$, whose positive generator is $L_s(\mathbf d)$ by
definition. Hence $L_s(\mathbf d)\mid\nu$. Taking $\nu=o_X$ proves
(ii) over $\CC$ and also proves (iii).

For (ii) over an arbitrary field of characteristic zero, take
$\nu=o_X$ over the given field. Lemma~\ref{lem:v2-descent} gives a
complex complete intersection of the same multidegree whose class is
annihilated by this integer $\nu$. The complex calculation gives
$L_s(\mathbf d)\mid\nu=o_X$, and part (i) gives $o_X\mid r$ over $k$.
\end{proof}

For a formal power series in $u$, write $[u^b]$ for its coefficient of
$u^b$. The calculation in \S\ref{sec:v2-obstruction} also recovers the
individual Chern-character components.

\begin{proposition}
\label{prop:v2-character}
Let $k=\CC$, let $i_*\xi=\nu\delta y^c$, and let $s$ be in one of the
ranges of Lemma~\ref{lem:v2-ci-range}. For $0\leq b\leq s$,
\[
 \ch_b(\xi)=
 \left([u^b]\,\nu\prod_{i=1}^c
       \frac{d_i(1-e^{-u})}{1-e^{-d_i u}}\right)h^b .
\]
\end{proposition}

\begin{proof}
By Lemma~\ref{lem:v2-character}, $\ch(\xi)$ agrees with
$\nu\delta/A_X(1-e^{-h})$ through degree $2s$. Since $1-e^{-h}$ has
zero constant term, we may substitute it in the series congruence of
Lemma~\ref{lem:v2-koszul}. A term divisible by $T^{s+1}$ then has
cohomological degree at least $2s+2$. For each factor the substitution
gives, as an identity of formal series,
\[
 B_{d_i}(1-e^{-u})
   =\frac{d_i}{1+e^{-u}+\cdots+e^{-(d_i-1)u}}
   =\frac{d_i(1-e^{-u})}{1-e^{-d_i u}} .
\]
The finite sum in the denominator has nonzero constant term $d_i$.
Evaluating the product at $u=h$ and taking degree $2b$ proves the formula.
\end{proof}

For example, let $E$ be an Ulrich bundle of rank $r$ on a hypersurface
of degree $D$. Take $\xi=[E]$ and $\nu=r$. To compute the first
components, write $B_D(1-e^{-u})=1+b_1u+b_2u^2+b_3u^3+O(u^4)$.
The identity
\[
 \frac{1-e^{-Du}}{Du}\,B_D(1-e^{-u})=\frac{1-e^{-u}}{u}
\]
gives, on comparing powers of $u$,
\begin{align*}
 b_1&=-\tfrac12+\tfrac D2=\tfrac{D-1}{2},\\
 b_2&=\tfrac16+\tfrac D2 b_1-\tfrac{D^2}{6}
       =\tfrac{(D-1)(D-2)}{12},\\
 b_3&=-\tfrac1{24}+\tfrac D2 b_2-\tfrac{D^2}{6}b_1+\tfrac{D^3}{24}
       =-\tfrac{(D-1)^2}{24}.
\end{align*}
Thus $\ch_j(E)=r b_j h^j$ for $1\leq j\leq\min\{s,3\}$, and
$\ch_0(E)=r$. In particular, if $m\geq3$, then
$c_1(E)=r(D-1)h/2$. The integral weak Lefschetz isomorphism gives
$H^2(X,\ZZ)=\ZZ h$ in this range, so $r(D-1)$ is even. For even $D$
this recovers the parity of $r$ in
\cite[Corollary~2]{RavindraTripathiRemarks}.

\subsection{The hypersurface case.}

For an integer $D\geq1$ and $s\geq0$, put
\[
 M(D,s)=\prod_{\substack{p\ {\rm prime}\\ p\mid D}}
            p^{\lfloor s/(p-1)\rfloor}.
\]
We will prove $L_s(D)=M(D,s)$ in
Theorem~\ref{thm:v2-single} of \S\ref{sec:v2-cancellation}.

\begin{corollary}
\label{cor:v2-hyp}
Let $X\subset\PP^{m+1}_k$ be a smooth hypersurface of degree $D\geq2$
and dimension $m\geq1$. Let $r$ be the rank of an Ulrich bundle on $X$.
\begin{enumerate}[label=\textup{(\roman*)}]
\item If $\operatorname{char}k=0$ and $s=\lfloor(m-1)/2\rfloor$, then
$M(D,s)\mid o_X\mid r$.
\item If $k=\CC$, $m=2a\geq4$, $D\geq3$, and $X$ is very general,
then $M(D,a)\mid o_X\mid r$.
\item If $\operatorname{char}k=0$ and $D$ is even, then
$2^{\lfloor(m-1)/2\rfloor}\mid r$. If, in addition, $k=\CC$,
$m=2a\geq4$, $D\geq4$ and $X$ is very general, then $2^a\mid r$.
\end{enumerate}
\end{corollary}

\begin{proof}
Take $c=1$ and $d_1=D$ in Theorem~\ref{thm:v2-ci}(ii).
Substitution of $L_s(D)=M(D,s)$ gives (i). In (ii), very general
means outside a countable union of proper closed subsets in the
parameter space of smooth degree-$D$ hypersurfaces. Under the stated
hypotheses every algebraic class in $H^{2a}(X,\QQ)$ is a multiple of
$h^a$ \cite[Proposition~4.1(iii)]{LopezRaychaudhuryBound}.
Theorem~\ref{thm:v2-ci}(iii) now gives $L_a(D)\mid o_X\mid r$.
Applying Theorem~\ref{thm:v2-single} with $s=a$ proves (ii).
Finally, if $2\mid D$, the factor of $M(D,s)$ at $p=2$ is
$2^{\lfloor s/(2-1)\rfloor}=2^s$. Applying (i) and (ii) gives (iii).
\end{proof}

\section{Cancellation bounds}
\label{sec:v2-cancellation}

We recall the notation of \S\ref{subsec:v2-complete-intersections}.
Let $\mathbf d=(d_1,\ldots,d_c)$ be a list of positive integers and set
$\delta=\prod_{i=1}^c d_i$.  For every positive integer $D$, write
\[
 B_D(T)=\frac{DT}{1-(1-T)^D}=\sum_{j\geq0}q_j(D)T^j,
 \qquad
 \prod_{i=1}^c B_{d_i}(T)=\sum_{j\geq0}q_j(\mathbf d)T^j.
\]
For every integer $s\geq0$, let $L_s(\mathbf d)$ be the smallest positive
integer $N$ such that $Nq_j(\mathbf d)\in\ZZ$ for $0\leq j\leq s$. 
 
For a prime $p$, let $v_p$ be the valuation on $\QQ$ normalized by
$v_p(p)=1$, with $v_p(0)=+\infty$.  A rational number is in
$\ZZ_{(p)}$ precisely when its valuation is nonnegative.  Notice that
 $\ZZ_{(p)}/p\ZZ_{(p)}=\mathbb F_p$.
The exponent of $p$ in $L_s(\mathbf d)$ is
\begin{equation}
 v_p(L_s(\mathbf d))=\max_{0\leq j\leq s}\{-v_p(q_j(\mathbf d))\}.
 \label{eq:v2-lcd-valuation}
\end{equation}
Indeed, a positive integer $N$ makes all coefficients through degree
$s$ integral precisely when $v_p(N)+v_p(q_j(\mathbf d))\geq0$ for each $p$ and
each $j\leq s$.

\subsection{The case $c=1$.}

\begin{lemma}
\label{lem:v2-reciprocal}
Write $G_D(T)=B_D(T)^{-1}=\sum_{j\geq0}g_jT^j$.  Then $g_0=1$,
$g_j=0$ for $j\geq D$, and for $0\leq j<D$ one has
\[
 g_j=\frac{(-1)^j}{D}\binom D{j+1}
     =\frac{(-1)^j}{j+1}\binom{D-1}{j}.
\]
The coefficients of $B_D$ satisfy
\[
 q_0(D)=1,\qquad
 q_j(D)=-\sum_{i=1}^j g_i q_{j-i}(D)\quad(j\geq1).
\]
\end{lemma}

\begin{proof}
The binomial theorem gives
\[
 G_D(T)=\frac{1-(1-T)^D}{DT}
       =\frac{1}{D}\sum_{k=1}^D(-1)^{k-1}\binom Dk T^{k-1}.
\]
The coefficient of $T^j$ is the summand with $k=j+1$.  The identity
$(j+1)\binom D{j+1}=D\binom{D-1}{j}$ gives its second expression.
The coefficient of $T^0$ in $G_DB_D=1$ gives $q_0(D)=1$.  The
coefficient of $T^j$ for $j\geq1$ gives
$0=q_j(D)+\sum_{i=1}^j g_iq_{j-i}(D)$.
\end{proof}

\begin{lemma}
\label{lem:v2-weight}
Suppose $p\mid D$.  For $j\geq1$ one has
\[
 j+(p-1)\,v_p(g_j)\geq0.
\]
Equality holds exactly at $j=p-1$, where $p g_{p-1}\equiv1\pmod p$.
\end{lemma}

\begin{proof}
It suffices to consider $g_j\ne0$.  Put $b=v_p(j+1)$.  The binomial
coefficient in the second expression for $g_j$ in
Lemma~\ref{lem:v2-reciprocal} is an integer, so $v_p(g_j)\geq-b$.
If $b=0$, we obtain $j+(p-1)\,v_p(g_j)\geq j>0$.  If $b\geq1$, then
$j+1\geq p^b$, and hence
\[
 j\geq p^b-1=(p-1)(1+p+\cdots+p^{b-1})\geq (p-1)b.
\]
The last inequality is strict when $b\geq2$.  Thus equality can hold
only when $b=1$ and $j=p-1$.  Since $p\mid D$ we have $p-1<D$.
At this index every denominator in the following product is a unit
modulo $p$, and
\[
 p g_{p-1}
 =(-1)^{p-1}\binom{D-1}{p-1}
 =(-1)^{p-1}\prod_{i=1}^{p-1}\frac{D-i}{i}
 \equiv(-1)^{p-1}(-1)^{p-1}=1 \pmod p .
\]
Equivalently, the units digit of $D-1$ in base $p$ is $p-1$, so
$\binom{D-1}{p-1}\equiv\binom{p-1}{p-1}=1\pmod p$
by \cite[\S 1, Lucas' theorem]{Granville}. In particular $v_p(g_{p-1})=-1$, which gives
equality.
\end{proof}

\begin{theorem}
\label{thm:v2-single}
Let $D\geq1$.  If $p\nmid D$, then $q_j(D)\in\ZZ_{(p)}$ for all
$j\geq0$.  If $p\mid D$, then
\begin{align}
 v_p(q_j(D))&\geq-\left\lfloor j/(p-1)\right\rfloor
       &&(j\geq0), \label{eq:v2-single-bound}\\
 p^k q_{k(p-1)}(D)&\equiv(-1)^k\pmod p
       &&(k\geq0). \label{eq:v2-single-residue}
\end{align}
In particular $v_p(q_{k(p-1)}(D))=-k$.  For every integer $s\geq0$,
\[
 L_s(D)=M(D,s)=\prod_{p\mid D}p^{\lfloor s/(p-1)\rfloor},
\]
where the empty product is $1$.
\end{theorem}

\begin{proof}
If $p\nmid D$, the coefficients $(-1)^j\binom D{j+1}/D$ belong to
$\ZZ_{(p)}$.  The recurrence in Lemma~\ref{lem:v2-reciprocal} now
gives $q_j(D)\in\ZZ_{(p)}$ by induction on $j$.

Suppose $p\mid D$.  The assertions for $j=0$ and $k=0$ follow from
$q_0(D)=1$.  Since $G_D(T)-1$ has zero constant term, the series
$B_D(T)=\sum_{\ell\geq0}(-1)^\ell(G_D(T)-1)^\ell$ is well defined.
For positive $j$, only the powers $1\leq\ell\leq j$ contribute to the
coefficient of $T^j$.  Thus
\[
 q_j(D)=\sum_{\ell=1}^j(-1)^\ell
 \sum_{\substack{j_1+\cdots+j_\ell=j\\ j_i\geq1}}
     g_{j_1}\cdots g_{j_\ell}.
\]
For each nonzero summand, Lemma~\ref{lem:v2-weight} gives
\[
 j+(p-1)\,v_p(g_{j_1}\cdots g_{j_\ell})
   =\sum_{i=1}^\ell \bigl(j_i+(p-1)\,v_p(g_{j_i})\bigr)\geq0 .
\]
The valuation of each nonzero product $g_{j_1}\cdots g_{j_\ell}$ is an
integer, so it is at least $\lceil-j/(p-1)\rceil$.  By the ultrametric
inequality and the fact that $v_p((-1)^\ell)=0$, we obtain
\begin{align*}
 v_p(q_j(D))
 &=v_p\!\left(\sum_{\ell=1}^j(-1)^\ell
      \sum_{\substack{j_1+\cdots+j_\ell=j\\ j_i\geq1}}
      g_{j_1}\cdots g_{j_\ell}\right)\\
 &\geq \min_{\substack{1\leq\ell\leq j\\
                 j_1+\cdots+j_\ell=j,\; j_i\geq1}}
      v_p(g_{j_1}\cdots g_{j_\ell})\\
 &\geq \left\lceil-\frac{j}{p-1}\right\rceil
      =-\left\lfloor\frac{j}{p-1}\right\rfloor .
\end{align*}
This proves \eqref{eq:v2-single-bound}.

Take $j=k(p-1)$ with $k\geq1$.  A summand of $q_{k(p-1)}(D)$ has the form
$(-1)^\ell g_{j_1}\cdots g_{j_\ell}$, where $j_1,\ldots,j_\ell$ are positive
integers with sum $k(p-1)$.  This summand has valuation $-k$ precisely
when $j_i+(p-1)v_p(g_{j_i})=0$ for every $i$.
Lemma~\ref{lem:v2-weight} then forces every $j_i=p-1$, and hence
$\ell=k$.  This gives the single term $(-1)^kg_{p-1}^k$.  Multiplying by
$p^k$ puts all the other summands in $p\ZZ_{(p)}$, so
\[
 p^k q_{k(p-1)}(D)\equiv (-1)^k(pg_{p-1})^k\equiv(-1)^k\pmod p .
\]
This proves \eqref{eq:v2-single-residue}.  The residue is nonzero, so
$v_p(q_{k(p-1)}(D))=-k$.

For any $p\mid D$, put $k=\lfloor s/(p-1)\rfloor$.  Inequality
\eqref{eq:v2-single-bound} gives $v_p(q_j(D))\geq-k$ for every
$j\leq s$.  The bound is attained at $j=k(p-1)$, since
$v_p(q_{k(p-1)}(D))=-k$.  Equation~\eqref{eq:v2-lcd-valuation} gives
$v_p(L_s(D))=k$.  The primes outside $D$ have exponent zero by the
first part.  Taking the product over $p\mid D$ proves the formula.
\end{proof}

In particular $v_2(q_j(D))=-j$ for every $j$ if $D$ is even.  For an
odd prime divisor of $D$, equality in \eqref{eq:v2-single-bound} need
only be used at multiples of $p-1$ to determine $v_p(L_s(D))$.

\subsection{The case $c>1$.}

\begin{proposition}
\label{prop:v2-residue-product}
For a prime $p\mid\delta$, let $t_p$ be the number of indices $i$
with $p\mid d_i$.  Then
\begin{align}
 v_p(q_j(\mathbf d))&\geq-\lfloor j/(p-1)\rfloor
     &&(j\geq0), \label{eq:v2-product-bound}\\
 p^kq_{k(p-1)}(\mathbf d)&\equiv
     (-1)^k\binom{t_p+k-1}{k}\pmod p
     &&(k\geq0). \label{eq:v2-product-residue}
\end{align}
If $p\nmid\delta$, every $q_j(\mathbf d)$ belongs to $\ZZ_{(p)}$.
\end{proposition}

\begin{proof}
The coefficient of $T^j$ in the product is
\[
 q_j(\mathbf d)=
 \sum_{\substack{j_1+\cdots+j_c=j\\j_i\geq0}}
       \prod_{i=1}^c q_{j_i}(d_i).
\]
Write $I=\{i:p\mid d_i\}$.  For $i\notin I$ the corresponding factor
is $p$-integral by Theorem~\ref{thm:v2-single}.  This proves the last
assertion when $I$ is empty.  Otherwise the same theorem gives, for
each summand,
\[
 v_p\!\left(\prod_{i=1}^c q_{j_i}(d_i)\right)
 \geq-\sum_{i\in I}\left\lfloor j_i/(p-1)\right\rfloor
 \geq-\left\lfloor j/(p-1)\right\rfloor .
\]
The last inequality follows from
$\sum_{i\in I}(p-1)\lfloor j_i/(p-1)\rfloor\leq\sum_{i=1}^c j_i=j$.
This proves \eqref{eq:v2-product-bound}.

To prove the congruence, put $j=k(p-1)$.  For each $i\in I$, write
$j_i=(p-1)k_i+r_i$ with $0\leq r_i<p-1$.  Summing the indices gives
\[
 (p-1)\left(k-\sum_{i\in I}k_i\right)
 =\sum_{i\in I}r_i+\sum_{i\notin I}j_i .
\]
If the right side is positive, the integer $k-\sum_{i\in I}k_i$ is at
least one.  Thus the summand has valuation at least $1-k$.  After multiplication by $p^k$ its
residue is zero.  If the right side is zero, then $j_i=0$ outside
$I$, and $j_i=(p-1)k_i$ inside $I$, with $\sum_{i\in I}k_i=k$.
In this case \eqref{eq:v2-single-residue} gives
\[
 p^k\prod_{i=1}^c q_{j_i}(d_i)
 =\prod_{i\in I}\bigl(p^{k_i}q_{(p-1)k_i}(d_i)\bigr)
 \equiv\prod_{i\in I}(-1)^{k_i}=(-1)^k\pmod p.
\]
The number of ordered $t_p$-tuples of nonnegative integers with sum
$k$ is $\binom{t_p+k-1}{k}$, by placing $t_p-1$ dividers among $k$
identical objects.  Adding their residues gives
\eqref{eq:v2-product-residue}.
\end{proof}

\begin{theorem}
\label{thm:v2-cancel}
For each prime $p\mid\delta$, let $Q_p$ be the smallest power of $p$
greater than or equal to $t_p$, allowing $Q_p=1=p^0$.  For every $s\geq0$,
\[
 \prod_{p\mid\delta}p^{\,Q_p\lfloor s/((p-1)Q_p)\rfloor}
 \ \mid\ L_s(\mathbf d)\ \mid\
 \prod_{p\mid\delta}p^{\,\lfloor s/(p-1)\rfloor}.
\]
\end{theorem}

\begin{proof}
If $\delta=1$, all $d_i=1$, and $B_1(T)=1$ gives $L_s(\mathbf d)=1$.
Fix a prime $p\mid\delta$ and an integer $k\geq0$ divisible by $Q_p$.
Since $Q_p$ is a power of $p$, the base-$p$ digits of $k$ at place values
below $Q_p$ are zero.  Since $0\leq t_p-1<Q_p$, adding $k$ to $t_p-1$
preserves every nonzero digit of $t_p-1$.  Lucas's theorem
\cite[\S 1]{Granville} therefore gives
\[
 \binom{k+t_p-1}{k}=\binom{k+t_p-1}{t_p-1}\equiv 1\pmod p.
\]
Substituting in \eqref{eq:v2-product-residue} gives
\[
 p^kq_{k(p-1)}(\mathbf d)\equiv(-1)^k\not\equiv0\pmod p,
 \qquad\text{so}\qquad v_p(q_{k(p-1)}(\mathbf d))=-k.
\]

Set $K=\lfloor s/(p-1)\rfloor$ and $k=Q_p\lfloor K/Q_p\rfloor
=Q_p\lfloor s/((p-1)Q_p)\rfloor$.  The integer $k$ is the largest multiple
of $Q_p$ with $k(p-1)\leq s$.  The coefficient at index $k(p-1)$ consequently
requires a factor of $p^k$ in $L_s(\mathbf d)$.  Conversely,
\eqref{eq:v2-product-bound} gives
$v_p(q_j(\mathbf d))\geq-\lfloor j/(p-1)\rfloor\geq-K$ for each $j\leq s$.
By \eqref{eq:v2-lcd-valuation} we obtain
\[
 k\leq v_p(L_s(\mathbf d))\leq K.
\]
No prime outside $\delta$ occurs in $L_s(\mathbf d)$ by
Proposition~\ref{prop:v2-residue-product}.  Multiplication over the
primes dividing $\delta$ gives the two divisibilities.
\end{proof}

For each $p\mid\delta$, put $K_p=\lfloor s/(p-1)\rfloor$.
Theorem~\ref{thm:v2-cancel} gives
\[
 0\leq K_p-v_p(L_s(\mathbf d))
   \leq K_p-Q_p\lfloor K_p/Q_p\rfloor\leq Q_p-1,
\]
since $K_p-Q_p\lfloor K_p/Q_p\rfloor$ is the remainder on dividing $K_p$
by $Q_p$.  If $p$ divides exactly one $d_i$, then $Q_p=1$ and hence
$v_p(L_s(\mathbf d))=K_p$.  For fixed $\mathbf d$, the error at each prime
is bounded independently of $s$.  Multiplying by $\log p$, summing over
$p\mid\delta$, and using $0\leq s/(p-1)-K_p<1$ gives
\[
 \log L_s(\mathbf d)
   =s\sum_{p\mid\delta}\frac{\log p}{p-1}+O_{\mathbf d}(1).
\]
If $\delta>1$, the sum is positive, so $L_s(\mathbf d)$ grows
exponentially with $s$.

\subsection{Examples}

The recurrence in Lemma~\ref{lem:v2-reciprocal} gives the first three
coefficients explicitly.  In fact
\[
 g_1=-\frac{D-1}{2},\qquad
 g_2=\frac{(D-1)(D-2)}{6},\qquad
 g_3=-\frac{(D-1)(D-2)(D-3)}{24}.
\]
Thus
\[
 q_1(D)=-g_1=\frac{D-1}{2},\qquad
 q_2(D)=g_1^2-g_2=\frac{D^2-1}{12},\qquad
 q_3(D)=-g_1^3+2g_1g_2-g_3=\frac{D^2-1}{24}.
\]
For these six multidegrees we obtain
\[
 \begin{array}{c|ccc|c}
 \mathbf d&q_1(\mathbf d)&q_2(\mathbf d)&q_3(\mathbf d)&L_3(\mathbf d)\\
 \hline
 (2)&1/2&1/4&1/8&8\\
 (3)&1&2/3&1/3&3\\
 (4)&3/2&5/4&5/8&8\\
 (6)&5/2&35/12&35/24&24\\
 (2,3)&3/2&17/12&25/24&24\\
 (2,2)&1&3/4&1/2&4
 \end{array}
\]
For a smooth complete intersection of dimension seven or eight over a
field of characteristic zero, $\lfloor(m-1)/2\rfloor=3$.  The last
column therefore divides every Ulrich rank in the corresponding row.

For a quadric, $B_2(T)=1/(1-T/2)$ gives $L_s(2)=2^s$.
Spinor bundles realize this rank on smooth complex quadrics when
$s=\lfloor(m-1)/2\rfloor$ \cite[Proposition~2.5]{Beauville}.
For a cubic, $G_3(T)=1-T+T^2/3$ gives
$q_j(3)=q_{j-1}(3)-q_{j-2}(3)/3$ for $j\geq2$.  In particular
$q_4(3)=1/3-(2/3)/3=1/9$ and $q_5(3)=1/9-(1/3)/3=0$, whereas the
coefficients at indices $2k$ have valuation $v_3(q_{2k}(3))=-k$.

\begin{example}
\label{ex:v2-two-three}
For $\mathbf d=(2,3)$ the prime $2$ divides only the first entry and
$3$ divides only the second.  Thus
\[
 L_s(2,3)=2^s3^{\lfloor s/2\rfloor}.
\]
For $s=1,2,3$ the respective values of $L_s(2,3)$ are $2,12,24$.  In
particular $24$ divides every Ulrich rank on a smooth complete
intersection of degrees $2$ and $3$ and dimension seven or eight in
characteristic zero.
\end{example}

\begin{example}
\label{ex:v2-two-quadrics}
For $\mathbf d=(2,2)$ we have
\[
 B_2(T)^2=\frac{1}{(1-T/2)^2}
         =\sum_{j\geq0}\frac{j+1}{2^j}T^j.
\]
The coefficient at index two is $3/4$ and that at index three is
$1/2$.  Hence $L_3(2,2)=4$.  On a smooth complex intersection of two
quadrics of dimension seven, the least positive Ulrich rank is $8$
and rank $12$ also occurs \cite[Theorem~A(1)]{JungLeeMoon}.
The order $o_X$ of the obstruction is divisible by $4$ and divides
both $8$ and $12$.  It follows that $o_X=4$, which is also the
greatest common divisor of the Ulrich ranks on $X$.
\end{example}

\begin{example}
\label{ex:v2-many-quadrics}
Fix $s\geq1$.  Choose an integer
$N\geq\max_{1\leq j\leq s}(j+v_2(j))$ and let $c=2^N$.  For the
list of $c$ entries all equal to $2$, the coefficient at index $j$ is
\[
 [T^j]B_2(T)^c=2^{-j}\binom{2^N+j-1}{j}.
\]
To compute its denominator for $1\leq j\leq s$, observe that
$j\leq s\leq N<2^N$.  For $1\leq i\leq j-1$, we have
$v_2(i)<N$, so $v_2(2^N+i)=v_2(i)$.  It follows that
\[
 v_2\binom{2^N+j-1}{j}
   =v_2\!\left(\frac{2^N}{j}
          \prod_{i=1}^{j-1}\frac{2^N+i}{i}\right)
   =N-v_2(j)\geq j.
\]
The binomial coefficient is therefore divisible by $2^j$.  This
proves $L_s(2,\ldots,2)=1$.  For every fixed positive dimension $m$,
general choices of $c$ quadrics in $\PP^{m+c}_{\CC}$ meet in a
smooth complete intersection, by successive applications of Bertini's
theorem.  Choosing $s=\lfloor(m-1)/2\rfloor$ gives examples with
trivial denominator obstruction in each dimension with $s\geq1$.
\end{example}

\section{Limitations of the obstruction}
\label{sec:v2-limitations}

\subsection{Odd dimensional hypersurfaces.}

In this subsection we
let $i:X\hookrightarrow\PP^{2a+2}_{\CC}$ be a smooth hypersurface of
degree $D\geq2$ and dimension $2a+1$, where $a\geq0$.  In this
subsection cohomology means rational singular cohomology of the complex
points.  Write $H=c_1(\cO_{\PP^{2a+2}}(1))$, $h=i^*H$, and
$x=(i^*y)^{\mathrm{an}}=1-[\cO_X(-1)^{\mathrm{an}}]\in KU^0(X^{\mathrm{an}})$.

\begin{lemma}
\label{lem:v2-odd-character}
If $E$ is an Ulrich bundle of rank $r$ on $X$, then
\[
  \ch(E)=rB_D(1-e^{-h})
       =\frac{rD}{1+e^{-h}+\cdots+e^{-(D-1)h}}.
\]
Consequently, the underlying topological bundle satisfies
\[
 [E^{\mathrm{an}}]\otimes 1=rB_D(x)
 \qquad\text{in } KU^0(X^{\mathrm{an}})\otimes\QQ.
\]
\end{lemma}

\begin{proof}
By weak Lefschetz, $H^{2j}(X,\QQ)=\QQ h^j$ for $0\leq j\leq a$.
Poincar\'e duality gives the same conclusion for $a<j\leq 2a+1$, since
$\int_X h^{2a+1}=D$. Thus $X$ satisfies $\mathrm{WL}_{2a+1}$, and the
calculation in the proof of Proposition~\ref{prop:v2-character}, with
$\xi=[E]$ and $\nu=r$, gives the stated formula in every degree.
For $2a+1\geq3$ and $D\geq3$, this formula also follows from
\cite[Lemma~4.1]{LopezRaychaudhuryTakahashi}.

Since the compact smooth manifold $X^{\mathrm{an}}$ has the homotopy type
of a finite CW complex, the topological Chern character is an isomorphism
from $KU^0(X^{\mathrm{an}})\otimes\QQ$ to even rational cohomology
\cite[Proposition~4.5, p.~111]{Hatcher}.
Since $\ch_{\rm top}(x)=1-e^{-h}$, the classes $rB_D(x)$ and
$[E^{\mathrm{an}}]\otimes 1$ both map to $rB_D(1-e^{-h})$.
Injectivity gives the claimed equality.
\end{proof}

\begin{lemma}
\label{lem:v2-fermat-plane}
There is  a continuous map $g:(\PP^a_{\CC})^{\mathrm{an}}\to X^{\mathrm{an}}$
and a class $z\in KU^0(X^{\mathrm{an}})$ such that
\[
 g^*x=1-[\cO_{\PP^a}(-1)^{\mathrm{an}}],
 \qquad x^{a+1}=S_D(x)z.
\]
\end{lemma}

\begin{proof}
We use the calculation on the Fermat hypersurface
$F=\{\sum_{j=0}^{2a+2}u_j^D=0\}$ of
\cite[Theorem~3.3]{LePotierBanica}.  Choose $\epsilon\in\CC$ with
$\epsilon^D=-1$.  On the linear subspace $L\simeq\PP^{a+1}$ defined by
$u_{2j+1}=\epsilon u_{2j}$ for $0\leq j\leq a$, the equation of $F$
reduces to $u_{2a+2}^{D}=0$.  Thus $F\cap L$ is the divisor
$D\Lambda$ on $L$, where $\Lambda=\{u_{2a+2}=0\}\subset L$ is a
linear $\PP^a$ contained in $F$.

We compute $[\cO_{D\Lambda}]$ in $K_0(F)$ in two ways.  On $F$,
the $a+1$ linear equations of $L$ cut out $D\Lambda$.  Its support
is $\Lambda\simeq\PP^a$, so its codimension in $F$ is $(2a+1)-a=a+1$.
Since $F$ is smooth, these equations form a regular sequence along
$D\Lambda$.  Their Koszul resolution of $\cO_{D\Lambda}$ has term
$\bigwedge^j(\cO_F(-1)^{\oplus(a+1)})\simeq
\cO_F(-j)^{\oplus\binom{a+1}{j}}$ in degree $j$.  Taking the
alternating sum gives
\begin{align*}
 [\cO_{D\Lambda}]
 &=\sum_{j=0}^{a+1}(-1)^j\binom{a+1}{j}[\cO_F(-j)]\\
 &=\sum_{j=0}^{a+1}\binom{a+1}{j}\bigl(-[\cO_F(-1)]\bigr)^j
   =\bigl(1-[\cO_F(-1)]\bigr)^{a+1}.
\end{align*}

On $L$, write $u=u_{2a+2}|_L$, so that $b\Lambda$ is defined by
$u^b=0$ for $1\leq b\leq D$.  For $1\leq b<D$, the restriction
$\cO_{(b+1)\Lambda}\to\cO_{b\Lambda}$ has kernel $(u^b)/(u^{b+1})$.
Locally, multiplication by $u^b$ takes $f$ modulo $u$ to $u^b f$
modulo $u^{b+1}$.  Since $u$ is a local nonzerodivisor on $L$, this
map is injective, and its image is $(u^b)/(u^{b+1})$.  The degree $b$
of $u^b$ accounts for the twist in the resulting short exact sequences
\[
 0\longrightarrow\cO_\Lambda(-b)
   \xrightarrow{\ \cdot u^b\ }\cO_{(b+1)\Lambda}
   \longrightarrow\cO_{b\Lambda}\longrightarrow0
 \qquad(1\leq b<D).
\]
All these thickenings lie in $D\Lambda$.  Pushing the sequences forward
along the closed immersion $D\Lambda\hookrightarrow F$ preserves exactness.
In $K_0(F)$ we therefore have
$[\cO_{(b+1)\Lambda}]-[\cO_{b\Lambda}]=[\cO_\Lambda(-b)]$.
Summing over $b$ and using
$\cO_\Lambda(-b)=\cO_\Lambda\otimes_{\cO_F}\cO_F(-b)$ gives
\[
 [\cO_{D\Lambda}]
 =[\cO_\Lambda]+\sum_{b=1}^{D-1}[\cO_\Lambda(-b)]
 =\sum_{b=0}^{D-1}[\cO_F(-1)]^b[\cO_\Lambda].
\]

Finally, apply the homomorphism $K_0(F)\to KU^0(F^{\mathrm{an}})$
to the two expressions for $[\cO_{D\Lambda}]$.  Put
$x_F=1-[\cO_F(-1)^{\mathrm{an}}]$.  If $V_\bullet\to\cO_\Lambda$
is a finite locally free resolution on $F$, the image of $[\cO_\Lambda]$
is $z_F=\sum_j(-1)^j[V_j^{\mathrm{an}}]$.  We obtain
\[
 x_F^{a+1}=\sum_{b=0}^{D-1}(1-x_F)^b z_F=S_D(x_F)z_F.
\]

The smooth degree-$D$ hypersurfaces form a nonempty Zariski open subset
of the projective space of equations, hence a path-connected complex
manifold.  Join $F$ to $X$ by a smooth path in this subset.
The universal hypersurface restricted to the path is a proper smooth
family and is differentiably trivial over the interval.  Since the
ambient line bundle $\cO(-1)$ restricts to the entire family, the
resulting diffeomorphism $f:F^{\mathrm{an}}\to X^{\mathrm{an}}$
identifies its restrictions to the two fibres
\cite[pp.~286--287]{LePotierBanica}.  In particular $f^*x=x_F$.
Take $g$ to be the inclusion of $\Lambda^{\mathrm{an}}$ followed by $f$
and put $z=(f^{-1})^*z_F$.  The two asserted identities follow.
\end{proof}

By Corollary~\ref{cor:v2-hyp}, the rank $r$ of an Ulrich bundle on $X$
must be divisible by $M(D,a)$.  We now show that whenever this divisibility
holds, there is a class in $KU^0(X^{\mathrm{an}})$ with the full Chern
character prescribed by Lemma~\ref{lem:v2-odd-character}.

The Buchweitz--Greuel--Schreyer conjecture predicts $r\geq 2^a$ for a
nonzero Ulrich bundle in dimension $2a+1$.  On a cubic hypersurface,
$M(3,a)=3^{\lfloor a/2\rfloor}\leq(\sqrt{3})^a<2^a$ for every $a\geq1$.
Thus even at a positive rank below the conjectural bound, the full
prescribed Chern character can come from an integral topological
$K$-class.  Its integrality alone cannot prove the bound in general.
On a cubic ninefold, for example, rank $9$ passes this test and the
conjectural bound is $16$.  Lemma~\ref{lem:v2-ninefold-chern} gives
$\int_X c_9(E)=-390$ at rank $9$.  Global generation supplies the
additional condition $\int_X c_9(E)\geq0$ that excludes this rank.

\begin{theorem}
\label{thm:v2-odd-exhaustion}
For every integer $r$, the class $rB_D(x)$ is in the image of
$KU^0(X^{\mathrm{an}})\to KU^0(X^{\mathrm{an}})\otimes\QQ$ if and only if
\[
  M(D,a)=\prod_{p\mid D}p^{\lfloor a/(p-1)\rfloor}\quad\text{divides } r .
\]
\end{theorem}

\begin{proof}
Suppose $rB_D(x)$ is the rationalisation of an integral class.
Pull it back by $g$ from Lemma~\ref{lem:v2-fermat-plane}.  If
$y=1-[\cO_{\PP^a}(-1)^{\mathrm{an}}]$ and
$B_D(T)=\sum_{j\geq0}q_j(D)T^j$, its pullback is
\[
 rB_D(y)=\sum_{j=0}^a r q_j(D)y^j.
\]
The classes $1,y,\ldots,y^a$ are an integral basis of $KU^0(\PP^a_{\CC})$.
It follows that $r q_j(D)\in\ZZ$ for $0\leq j\leq a$.  By
Theorem~\ref{thm:v2-single} this is equivalent to $M(D,a)\mid r$.

Conversely, suppose $M(D,a)\mid r$.  By the same theorem,
\[
 P(T)=\sum_{j=0}^a r q_j(D)T^j\in\ZZ[T].
\]
Since $S_D B_D=D$,
\[
 rD-S_D(T)P(T)=S_D(T)\bigl(r B_D(T)-P(T)\bigr)
                   \equiv 0\pmod{T^{a+1}}.
\]
The left side has integer coefficients, so there is a polynomial
$Q(T)\in\ZZ[T]$ with $rD-S_D(T)P(T)=T^{a+1}Q(T)$.
Use the class $z$ of Lemma~\ref{lem:v2-fermat-plane} and set
$\alpha=P(x)+zQ(x)$ in integral topological $K$-theory.  Then
\[
 S_D(x)\alpha
 =S_D(x)P(x)+S_D(x)zQ(x)
 =S_D(x)P(x)+x^{a+1}Q(x)=rD.
\]
The class $x$ is the restriction of the nilpotent hyperplane generator
on $\PP^{2a+2}_{\CC}$.  Hence $S_D(x)$ is a unit after rationalisation,
as its constant term is $D$.  Dividing the last identity by this unit
gives $\alpha\otimes1=rB_D(x)$.
\end{proof}

\begin{example}
On a smooth complex cubic threefold $a=1$ and $M(3,1)=1$.  For $r=1$
we have $S_3(T)=3-3T+T^2$ and $B_3(T)=1+T+\tfrac23T^2+O(T^3)$.
The preceding construction gives $P(T)=1+T$ and
\[
 3-(3-3T+T^2)(1+T)=2T^2-T^3=T^2(2-T).
\]
Hence the full rational class $B_3(x)$ is the rationalisation of
$1+x+(2-x)z$, even though the coefficient of $T^2$ is $2/3$.
\end{example}

\subsection{An example.}

We shall apply the preceding Chern character formula to a ninefold.
We first record how to compute the Chern numbers that enter the argument.

\begin{lemma}
\label{lem:v2-ninefold-chern}
Suppose $E$ is an Ulrich bundle of rank $r$ on a smooth complex
hypersurface of dimension nine and degree $D\geq 2$.  Write
$c_j(E)=C_j(r,D)h^j$ in rational cohomology for $0\leq j\leq9$.
Then $C_8(8,D)<0$, $C_9(9,D)<0$, and $C_9(10,5)=-14868$.
\end{lemma}

\begin{proof}
Recall that $[t^i]F(t)$ denotes the coefficient of $t^i$ in the
formal power series $F(t)$. Define
$p_i=r\,i!\,[t^i]B_D(1-e^{-t})$, so $p_0=r$ and
$\ch_i(E)=p_i h^i/i!$ for $0\leq i\leq 9$.
We have
\[
 \left(\sum_{i\geq0}\frac{p_i}{i!}t^i\right)
 \left(\sum_{b\geq0}\frac{(-D)^b}{(b+1)!}t^b\right)
 =r\sum_{j\geq0}\frac{(-1)^j}{(j+1)!}t^j
\]
as the second factor is $(1-e^{-Dt})/(Dt)$ and the right side
is $r(1-e^{-t})/t$. The terms contributing to $t^j$ are those with
$b=j-i$. Equating coefficients gives
\[
 \sum_{i=0}^{j}\frac{p_i(-D)^{j-i}}{i!\,(j+1-i)!}
 =\frac{r(-1)^j}{(j+1)!}.
\]
Multiplying by $(j+1)!$ turns the factorial ratio into $\binom{j+1}{i}$.
The last term is then $(j+1)p_j$, so for $j\geq1$,
\[
 (j+1)p_j
 =r(-1)^j-\sum_{i=0}^{j-1}\binom{j+1}{i}(-D)^{j-i}p_i.
\]
Let $x_1,\ldots,x_r$ be the Chern roots of $E$. Since $c_j(E)$ is
their $j$th elementary symmetric function, the $j$th Newton identity
\cite[Ch.~I, \S2, $(2.11')$, p.~23]{Macdonald} gives
\[
 j\,c_j(E)=\sum_{i=1}^j (-1)^{i-1}c_{j-i}(E)
 \bigl(x_1^i+\cdots+x_r^i\bigr).
\]
The power sum in parentheses is $i!\ch_i(E)=p_i h^i$. Substituting
$c_k(E)=C_k h^k$ and comparing coefficients of $h^j$ gives
\[
 j C_j=\sum_{i=1}^j (-1)^{i-1}p_i C_{j-i}
 \qquad(1\leq j\leq9),\qquad C_0=1.
\]
For instance $p_1=r(D-1)/2$, $p_2=r(D-1)(D-2)/6$,
$C_1=p_1$, and $2C_2=p_1^2-p_2$. For $r=9$ and $D=3$ this gives
$p_1=9$, $p_2=3$, and $C_2=(81-3)/2=39$.
Iterating these two recurrences
at rank eight through $j=8$ and at rank nine through $j=9$, and
collecting powers of $u=D-1$, gives
\begin{align*}
 C_8(8,D)
 &=-\frac{u(2u+1)(4u+3)(8u+7)}{85050}
   (14u^4+176u^3+374u^2+381u+135),\\
 C_9(9,D)
 &=-\frac{u^2(3u+2)(9u+8)}{11468800}
   \bigl(2361u^5+31562u^4+82668u^3\\
 &\hspace{43mm}{}+103352u^2+61632u+13440\bigr).
\end{align*}
Every factor after the minus sign is positive for $u>0$.
We obtain:
\[
\begin{array}{c|rrrrrrrrrr}
 (r,D)\backslash j &0&1&2&3&4&5&6&7&8&9\\ \hline
 (9,3) &1&9&39&105&189&231&201&135&-80&-130\\
 (10,5)&1&20&190&1120&4487&12628&25360&36800&28027&-14868
\end{array}
\]
\end{proof}

\begin{proposition}
\label{prop:v2-odd-ranks}
Let $X\subset\PP^{m+1}_k$ be a smooth hypersurface of odd degree
$D\geq3$ over a field of characteristic zero.  Suppose $m\geq9$.
Every nonzero Ulrich bundle on $X$ has rank at least $10$.
If $3\mid D$, its rank is at least $18$.  If $D=5$, its rank is at
least $15$.
\end{proposition}

We use the degeneracy-locus argument of Lopez and Raychaudhury
\cite[proof of Corollary~4.2, p.~6]{LopezRaychaudhuryBound} to exclude
the ranks for which Lemma~\ref{lem:v2-ninefold-chern} gives a negative
Chern number.

\begin{proof}
A standard argument shows that we may thus work over $\CC$.

Let $E$ be an Ulrich bundle of rank $r>0$ on $X$. Restriction to a
smooth hyperplane section preserves rank and the Ulrich property, so we
may assume $m=9$, where
\cite[Theorem~1(ii)]{LopezRaychaudhuryBound} gives $r\geq8$.

An Ulrich bundle is globally generated.  For a globally generated
bundle of rank $r\leq9$ on the smooth ninefold $X$, a general section
has empty zero scheme or a zero scheme of codimension $r$ representing
$c_r(E)$.  Its degree after intersection with $9-r$ general hyperplanes
is therefore nonnegative.  If $r=8$ or $r=9$, Lemma~\ref{lem:v2-ninefold-chern}
instead gives
\[
 \int_X c_r(E)h^{9-r}
   =C_r(r,D)\int_X h^9=D\,C_r(r,D)<0 .
\]
Both ranks are excluded, proving $r\geq10$.

When $3\mid D$, the factor of $M(D,4)$ at $3$ is
$3^{\lfloor4/(3-1)\rfloor}=9$.  Corollary~\ref{cor:v2-hyp} gives
$9\mid r$, so $r\geq18$.  For $D=5$ the same corollary gives
$5^{\lfloor4/(5-1)\rfloor}=5\mid r$.  It remains to exclude $r=10$.
A general section of a globally generated bundle of rank ten on a
ninefold is nowhere zero.    Such a section gives an exact
sequence of vector bundles
\[
 0\longrightarrow\cO_X\longrightarrow E\longrightarrow G\longrightarrow0.
\]
The quotient $G$ is globally generated of rank nine and $c(G)=c(E)$.
The top Chern number of $G$ must be nonnegative, yet
\[
 \int_X c_9(G)=\int_X c_9(E)=5\, C_9(10,5)=5(-14868)<0 .
\]
Thus $r\geq15$.
\end{proof}

\begin{example}
\label{ex:v2-cubic-ninefold}
For a smooth complex cubic ninefold, Theorem~\ref{thm:v2-odd-exhaustion}
gives $M(3,4)=9$, so $9B_3(x)$ is an integral virtual class.
If an Ulrich bundle $E$ had rank nine, Lemma~\ref{lem:v2-ninefold-chern}
would give $\int_X c_9(E)=3C_9(9,3)=-390$, contradicting global generation.
Every nonzero Ulrich bundle on
the cubic ninefold therefore has rank at least $18$.
\end{example}

\section{The local case}
\label{sec:v2-local}

Let $k$ be a field and let
\[
  R=k[[x_0,\ldots,x_n]]/(f),\qquad n\geq 2.
\]
Write $\mathfrak m$ for the maximal ideal of $R$.  Suppose that the
first nonzero homogeneous term $f_D$ of $f$ has degree $D\geq 2$.
The tangent cone has graded ring
\[
  S=k[x_0,\ldots,x_n],\qquad
  A=\operatorname{gr}_{\mathfrak m}R=S/(f_D),
  \qquad X=\operatorname{Proj}A\subset\PP^n_k.
\]
The hypersurface $X$ has dimension $n-1$.  For a nonzero finitely
generated $R$-module $N$, write $\mu_R(N)=\dim_k(N/\mathfrak mN)$,
and let $e_{\mathfrak m}(N)$ denote its Hilbert--Samuel multiplicity.
The module is maximal Cohen--Macaulay if $\operatorname{depth}_R N=n$.
Such a module is called maximally generated, or Ulrich, if
$\mu_R(N)=e_{\mathfrak m}(N)$ \cite[\S1]{BrennanHerzogUlrich}.

\subsection{Passage to the projectivised tangent cone}

\begin{lemma}
\label{lem:v2-local-linear}
Over any field $k$, every nonzero maximal Cohen--Macaulay $R$-module
satisfies $\mu_R(N)\leq e_{\mathfrak m}(N)$. If equality holds, put
$b=\mu_R(N)$. Then $G=\operatorname{gr}_{\mathfrak m}N$ has a graded
free resolution
\[
 0\longrightarrow S(-1)^b\longrightarrow S^b\longrightarrow G
 \longrightarrow0.
\]
\end{lemma}

\begin{proof}
The inequality follows from \cite[Proposition~1.1]{BrennanHerzogUlrich}.
In the equality case, \cite[Corollary~1.6]{BrennanHerzogUlrich} gives
$\operatorname{depth}_S G=n$. The Auslander--Buchsbaum formula gives
$\operatorname{pd}_S G=1$. Since $G$ is generated by its $b$-dimensional
degree-zero component and $f_D G=0$, its minimal graded free resolution
has the form
\[
 0\longrightarrow \bigoplus_{j=1}^b S(-a_j)
 \longrightarrow S^b\longrightarrow G\longrightarrow 0.
\]
The two free ranks agree after tensoring with the fraction field of $S$,
and minimality gives $a_j\geq 1$. The Hilbert series of $G$ is therefore
\[
 \frac{b-\sum_{j=1}^b z^{a_j}}{(1-z)^{n+1}}
 =\frac{\sum_{j=1}^b\sum_{q=0}^{a_j-1}z^q}{(1-z)^n}.
\]
Evaluating the last numerator at $z=1$ gives the multiplicity of $G$,
which is $e_{\mathfrak m}(N)=b$. Thus $\sum_{j=1}^b a_j=b$, so every
$a_j=1$.
\end{proof}

\begin{theorem}
\label{thm:v2-local}
Suppose that $X=V(f_D)\subset\PP^n_k$ is smooth over $k$.  If $N$ is a
maximally generated maximal Cohen--Macaulay $R$-module of rank $r$, then
$\widetilde{\operatorname{gr}_{\mathfrak m}N}$ is an Ulrich bundle of
rank $r$ on $X$.  In characteristic zero, putting
$s=\lfloor(n-2)/2\rfloor$, one has
\[
  \prod_{p\mid D}p^{\lfloor s/(p-1)\rfloor}\mid r.
\]
In particular $2^s\mid r$ when $D$ is even.
\end{theorem}

\begin{proof}
A smooth hypersurface of positive dimension in $\PP^n_k$ is
geometrically integral and  thus $A$ is a domain.  The $\mathfrak m$-adic
filtration of $R$ is separated, so the product of two nonzero elements
has nonzero initial form in $A$.  Hence $R$ is also a domain, and
$r=\dim_{\operatorname{Frac}(R)}(N\otimes_R\operatorname{Frac}(R))$
is defined.

The Hilbert series of $A$ is
\[
  \frac{1-z^D}{(1-z)^{n+1}}
    =\frac{1+z+\cdots+z^{D-1}}{(1-z)^n}.
\]
Its multiplicity is therefore $D$.  The cumulative Hilbert function of
$A$ is the Hilbert--Samuel function of $R$, so $e_{\mathfrak m}(R)=D$
as well.  The same equality of functions holds for $G$ and $N$.
Writing $A_+$ for the homogeneous maximal ideal and applying the
associativity formula for multiplicity over the two domains gives
\[
 D\,\rk_A G=e_{A_+}(G)
           =e_{\mathfrak m}(N)
           =r e_{\mathfrak m}(R)=Dr.
\]
In particular $\rk_A G=r$ and $\mu_R(N)=Dr$.

Set $E=\widetilde G$ and let $i:X\hookrightarrow\PP^n_k$ denote the
inclusion.  Sheafification of Lemma~\ref{lem:v2-local-linear} gives
\[
 0\longrightarrow\cO_{\PP^n_k}(-1)^{Dr}
   \longrightarrow\cO_{\PP^n_k}^{Dr}
   \longrightarrow i_*E\longrightarrow0 .
\]
Since $G$ is maximal Cohen--Macaulay over $A$ and $X$ is smooth,
$E=\widetilde G$ is locally free of rank $\rk_A G=r$.
The displayed linear resolution of $i_*E$ shows that $E$ is Ulrich.
In characteristic zero, the divisibility assertions follow from
Corollary~\ref{cor:v2-hyp} applied to $X$, which has dimension $n-1$.
\end{proof}

For an isolated complex hypersurface singularity of dimension $n$,
the Buchweitz--Greuel--Schreyer conjecture
\cite[Conjecture~A]{BuchweitzGreuelSchreyer} predicts
that every nonzero maximal Cohen--Macaulay module without a free summand
has rank at least $2^{\lfloor(n-2)/2\rfloor}$.
A smooth projectivised tangent cone gives an isolated singularity, and
for even $D$ Theorem~\ref{thm:v2-local} proves this bound for Ulrich
modules.

\begin{example}
\label{ex:v2-local-singular}
We construct an isolated four-dimensional hypersurface singularity of
multiplicity two with an Ulrich module of rank three. Thus the even-rank
conclusion of Theorem~\ref{thm:v2-local} can fail when the projectivised
tangent cone is singular. Let
\[
 g=xy(x+y)+z^3,\qquad R=\CC[[x,y,z,u,v]]/(uv+g).
\]
By the Jacobian criterion, the origin is an isolated singularity.
Thus $R$ is regular in codimension one. Since $R$ is a hypersurface,
it is Cohen--Macaulay, hence a normal local domain by Serre's criterion.
Its initial form is $uv$, so its multiplicity
is $2$ and its projectivised tangent cone is the singular union
$V(u)\cup V(v)$ in $\PP^4_{\CC}$.

Since $e_{\mathfrak m}(R)=2$, a maximal Cohen--Macaulay module of rank
three is Ulrich precisely when it has six minimal generators. We construct
such a module from the following determinantal representation of $g$.
\[
 A_3=\begin{pmatrix}x&z&0\\0&y&z\\z&0&x+y\end{pmatrix},
 \qquad B_3=\operatorname{adj}(A_3).
\]
Expanding the determinant gives $\det A_3=xy(x+y)+z^3=g$.
Thus $A_3B_3=B_3A_3=gI_3$, so the matrices
\[
 C_3=\begin{pmatrix}uI_3&A_3\\-B_3&vI_3\end{pmatrix},
 \qquad
 C'_3=\begin{pmatrix}vI_3&-A_3\\B_3&uI_3\end{pmatrix}
\]
satisfy $C_3C'_3=C'_3C_3=(uv+g)I_6$.
Set $N_3=\operatorname{coker} C_3$, taking the cokernel over the ambient
power series ring $\CC[[x,y,z,u,v]]$. Since $uv+g$ is a nonzerodivisor there,
the identity $C'_3C_3=(uv+g)I_6$ shows that multiplication by $C_3$ is
injective. The identity $C_3C'_3=(uv+g)I_6$ shows that $uv+g$ annihilates
$N_3$, so $N_3$ is an $R$-module. Thus $N_3$ has a free resolution of length one over the
regular local ring of dimension five. Its projective dimension is
exactly one since it is nonzero and annihilated by $uv+g$.
The Auslander--Buchsbaum formula gives depth four, equal to $\dim R$.
After inverting $u$, block elimination changes $C_3$ into a diagonal
block matrix with blocks $uI_3$ and
$vI_3+u^{-1}B_3A_3=u^{-1}(uv+g)I_3=0$ over $R[1/u]$.
Consequently $\rk_R N_3=3$. All entries of $C_3$ lie in the maximal
ideal, so $\mu_R(N_3)=6$. The associativity formula gives
$e_{\mathfrak m}(N_3)=2\rk_R N_3=6$. Thus $N_3$ is an Ulrich module
of rank three.
\end{example}

\end{document}